\documentclass[11pt,a4paper]{article}
\usepackage[a4paper,margin=27mm,headheight=15pt]{geometry}
\usepackage{amsmath,amssymb,amsthm,mathtools}
\usepackage{array,enumitem,fancyhdr}
\usepackage[hidelinks]{hyperref}
\newcommand{\Z}{\mathbb Z}

\newcommand{\fall}[2]{(#1)_{\underline{#2}}}

\theoremstyle{plain}
\newtheorem{theorem}{Theorem}[section]
\newtheorem{lemma}[theorem]{Lemma}
\newtheorem{proposition}[theorem]{Proposition}
\newtheorem{corollary}[theorem]{Corollary}
\theoremstyle{definition}

\newtheorem{remark}[theorem]{Remark}
\setlist{nosep,leftmargin=2em}
\allowdisplaybreaks[2]
\makeatletter
\ExplSyntaxOn
\seq_new:N \g_manuscript_authors_seq
\tl_new:N \g_manuscript_addresses_tl
\RenewDocumentCommand \author { O{} m }
  { \seq_gput_right:Nn \g_manuscript_authors_seq { \MakeUppercase{#2} } }
\cs_set:Npn \@author
  { \normalfont\footnotesize \seq_use:Nnnn \g_manuscript_authors_seq {~AND~} {,~} {,~AND~} }
\NewDocumentCommand \address { O{} m }
  { \tl_gput_right:Nn \g_manuscript_addresses_tl
      { \par\addvspace{.6\baselineskip}\noindent\hspace*{1em}
        \tl_if_blank:nF {#1} { (#1)~ }\textsc{#2}\par\nobreak } }
\NewDocumentCommand \email { m }
  { \tl_gput_right:Nn \g_manuscript_addresses_tl
      { \noindent\hspace*{1em}\textit{Email~address:}~
        \href{mailto:#1}{\texttt{\detokenize{#1}}}\par } }
\AtEndDocument
  { \par\vbox { \footnotesize\setlength{\parskip}{0pt}
      \tl_use:N \g_manuscript_addresses_tl } }
\ExplSyntaxOff
\newcommand{\manuscripttitlenote}[1]{%
  \begingroup
  \long\def\@makefntext##1{\noindent\hspace*{1em}##1}%
  \footnotetext[0]{#1}%
  \endgroup}
\renewcommand{\thanks}[1]{\g@addto@macro\@thanks{\manuscripttitlenote{#1}}}
\newcommand{\keywords}[1]{\thanks{\textit{Key words and phrases.} #1}}
\makeatother

\hypersetup{pdftitle={Exact Tiling Probabilities for Prime-Power and Two-Prime-Power Cardinalities}}
\title{Exact Tiling Probabilities for Prime-Power\\and Two-Prime-Power Cardinalities}
\hypersetup{pdfkeywords={Translational tilings of the integers; natural density; cyclotomic polynomials; p-adic digits; Haar probability; finite Fourier analysis; exact enumeration}}
\hypersetup{pdfauthor={Xianyang Xu, Wenchuan Hu, Chao Wang, Erxiao Wang, Fuhai Zhu}}
\author[X. Xu]{Xianyang Xu}
\address[Xianyang Xu]{Zhejiang Normal University}
\email{xxy123456@zjnu.edu.cn}
\author[W. Hu]{Wenchuan Hu}
\address[Wenchuan Hu]{Sichuan University}
\email{wenchuan@scu.edu.cn}
\author[C. Wang]{Chao Wang}
\address[Chao Wang]{Nankai University}
\email{wangchao@nankai.edu.cn}
\author[E. Wang]{Erxiao Wang}
\address[Erxiao Wang]{Zhejiang Normal University}
\email{wang.eric@zjnu.edu.cn}
\author[F. Zhu]{Fuhai Zhu}
\address[Fuhai Zhu]{Nanjing University}
\email{zhufuhai@nju.edu.cn}
\thanks{Erxiao Wang is the corresponding author. Research was supported by
the National Natural Science Foundation of China (NSFC-RGC 12361161603).}
\date{}
\begin{document}
\maketitle
\vspace{-1em}
\begin{abstract}
Choose an $m$-element subset of a long integer interval uniformly
at random. What is the probability that it tiles the integers by
translation? For every fixed $m\ge2$ with at most two distinct
prime factors, we prove that the limiting probability exists and
is a positive rational number. We compute it by a finite product
for prime powers and by a recursion for two primes. The recursion
also counts tiles in finite cyclic groups. We find the fraction
of tiles having an arithmetic progression as a complement.
For intervals of length $W$, the optimal error after
the first correction is of order $W^{-2}$ for $m\ge5$. For three
and four points it is of order $W^{-2}\log W$. In these two cases
we determine all limiting coefficients and the coefficient for
almost all lengths.
\end{abstract}

\section{Introduction}
A finite set $A\subset\Z$ tiles the integers if every integer has a
unique representation $a+b$ with $a\in A$ and $b$ in some set
$B\subset\Z$. We write $A\oplus B=\Z$ and call $B$ a complement
of $A$. Choose $A$ uniformly among the $m$-element subsets of
$[W]=\{0,\ldots,W-1\}$, where $W\ge m\ge2$. Counting distinct
translates separately, put
\[
 P_m(W)=\frac{\#\{A\subseteq[W]:|A|=m,\ A\text{ tiles }\Z\}}{\binom Wm},
 \qquad \delta_m=\lim_{W\to\infty}P_m(W).
\]
For $m$ with at most two distinct prime factors we prove that the
limit exists and is rational. The denominators can be large even for
small sets. For example,
\[
 \delta_4=\frac{1}{7},\qquad
 \delta_6=\frac{937}{52514},\qquad
 \delta_{12}=\frac{7952521135146620860}{145408236205341917134327}.
\]
Why does doubling the size from six to twelve take the denominator
from five digits to twenty-four? Four points require two branching
levels in a single binary tree. Six points require one binary and
one ternary level. Twelve points introduce no new prime, but the
extra binary split can give two six-point configurations sharing
the same ternary level. Section~\ref{sec:examples} derives the three
fractions.

How much of each probability comes from complete residue systems
modulo $m$? These are precisely the sets that tile with an arithmetic
progression as a complement, since its step must be $m$. Their
probability tends to $B_m=m!/m^m$. Thus $\rho_m=\delta_m/B_m-1$
is the limiting ratio of the number of tiles without such a
complement to the number with one.

Indeed, for $W=am+r$ with $0\le r<m$, the number of complete
residue systems in $[W]$ is $(a+1)^r a^{m-r}$, the fixed-size
term in \cite[Proposition~3.1]{GLT2026}. Dividing by $\binom Wm$
and taking the limit gives $B_m$. Among all $m$-point tiles the
limiting fraction without an arithmetic progression complement
is therefore $\rho_m/(1+\rho_m)$, namely $1/9$ for three points
and $11/32$ for four.

The picture changes when the size is allowed to vary. Benjamini,
Kozma, and Tzalik~\cite{BKT2026} counted tiles of all sizes in a
window of length $W$, obtaining $3^{W/3+o(W)}$ in dimension one.
Ghosal, Lim, and Tzalik~\cite{GLT2026} found a precise asymptotic
and showed that almost every such tile admits an arithmetic
progression complement. The sum over sizes weights $P_m(W)$ by
$\binom Wm$. We keep $m$ fixed as $W$ grows.

For this same fixed-size model, Bollob\'as, Janson, and Riordan
\cite[Corollary~7.5]{BJR2011} showed that the optimal covering
efficiency tends to one in probability. Exact tiling asks when the
efficiency equals one. Even for three points the limiting probability
of that event is only $1/4$.

\subsection*{From digits to counts}
The prime-power characterization goes back to Newman~\cite{Newman77}.
Coven and Meyerowitz~\cite{CM99} characterized integer tiles with
at most two distinct prime divisors in their cardinality. In the
two-prime case the decomposition of Sands~\cite{Sands79}, developed
in the study of Keller's conjecture for cyclic groups, gives a
particularly useful alternative. When neither first digit is
selected, all points agree in the first digit of at least one
coordinate. One can count the two alternatives recursively and
subtract their intersection.

Fixing the selected levels fixes a modulus. Between successive
selected levels a run of digits may vary, and we record the number
of possible words in each such gap. The recursion makes the count
a polynomial in these numbers. This converts a sum over arbitrarily
large periods into finitely many geometric sums. It also explains
why the same polynomial gives finite cyclic counts. For cyclic
groups of order divisible by at most two distinct primes, the
equivalence of tiling and spectrality in the preprint of Fan and
Kiss~\cite[Corollary~1.4]{FK2026} yields the spectral counts in
Corollary~\ref{cor:spectral-count}. The probability formulas for
integer tiles use only the classical structural results above.

\begin{theorem}\label{thm:main-prime}
For a prime $p$ and an integer $e\ge1$, the limit $\delta_{p^e}$ exists and
\begin{equation*}
 \delta_{p^e}=\frac{(p^e)!}{(p^e)^{p^e}}
 \prod_{k=0}^{e-1}\frac{1}{1-p^{p^k-p^e}}.
\end{equation*}
\end{theorem}

For distinct primes $p,q$ and $m=p^\alpha q^\beta$, where $\alpha,\beta\ge1$, a
configuration with selected levels $I=\{a_1<\cdots<a_\alpha\}$ and
$J=\{b_1<\cdots<b_\beta\}$ is counted modulo $n=p^{a_\alpha}q^{b_\beta}$.
More precisely, let $c(I,J)$ denote the number of $m$-element subsets of
$\mathbb Z/n\mathbb Z$ whose masks vanish at all primitive roots of unity of orders
$p^{a_i}$, $q^{b_j}$ and $p^{a_i}q^{b_j}$. Put $a_0=b_0=0$,
$g_i=a_i-a_{i-1}-1$, $h_j=b_j-b_{j-1}-1$, $P_i=p^{g_i}$ and $Q_j=q^{h_j}$.
Write $\boldsymbol P=(P_i)_{i=1}^{\alpha}$ and
$\boldsymbol Q=(Q_j)_{j=1}^{\beta}$.

\begin{theorem}\label{thm:main-two}
The canonical count is an integer polynomial
$c(I,J)=C_{\alpha,\beta}(\boldsymbol P;\boldsymbol Q)$. It is
computed by the two-prime recursion of Theorem~\ref{thm:gap-polynomial}
in Section~\ref{sec:recurrence}.
Write
\[
 C_{\alpha,\beta}=\sum_{\boldsymbol u,\boldsymbol v}
 a_{\boldsymbol u,\boldsymbol v}\prod_i P_i^{u_i}\prod_j Q_j^{v_j}.
\]
Every monomial with nonzero coefficient satisfies
$1\le u_i\le p^{i-1}q^\beta<m$ and $1\le v_j\le q^{j-1}p^\alpha<m$.
The limit $\delta_m$ exists and is the rational number
\begin{equation}\label{eq:probability-formula}
 \delta_m=\frac{m!}{m^m}
 \sum_{\boldsymbol u,\boldsymbol v}a_{\boldsymbol u,\boldsymbol v}
 \prod_{i=1}^{\alpha}(1-p^{u_i-m})^{-1}
 \prod_{j=1}^{\beta}(1-q^{v_j-m})^{-1}.
\end{equation}
\end{theorem}

Theorems~\ref{thm:array-sum} and~\ref{thm:one-axis} give,
respectively, a finite signed array expansion and a positive
branching-profile expansion when one prime exponent is $1$.
Proposition~\ref{prop:finite-period} uses the same polynomial to count
tiles in finite cyclic groups.

\subsection*{What the modulus tells us about finite intervals}
A fixed residue pattern becomes nearly uniform in a long interval.
The difficulty in passing to the limit is that its modulus can be
larger than the interval. To control the sum of these errors we need
the frequency of large moduli.

For a selected-level list $S$, let $n(S)$ be its canonical modulus and
$c(S)$ its number of canonical configurations, as in
Section~\ref{sec:complement}.  The associated success event in the digit
model has mass $\mu(S)=m!c(S)/n(S)^m$.  Define
\[
 \mathcal H_m(t)=\sum_{n(S)>t}\mu(S),\qquad
 \mathcal M_m(s)=\sum_S n(S)^s\mu(S)\quad(s\ge0),
 \qquad
 \sigma_m=m-\frac{m}{P^-(m)},
\]
where $P^-(m)$ is the least prime divisor of $m$.
These are unconditioned success masses; the conditional tail and moments
are obtained by dividing by $\delta_m$.

\begin{theorem}\label{thm:main-moments}
For every $m\ge2$ with at most two distinct prime factors,
\[
 \mathcal H_m(t)\asymp_m t^{-\sigma_m}\quad(t\longrightarrow\infty),
 \qquad
 \mathcal M_m(s)<\infty\quad\Longleftrightarrow\quad 0\le s<\sigma_m.
\]
For every integer $0\le s<\sigma_m$, the moment $\mathcal M_m(s)$ is rational.
The exact expressions for all finite real moments are obtained from
the probability formulas by adding $s$ to each geometric-series exponent
and multiplying by $m^s$; see Section~\ref{sec:window}.
\end{theorem}

Put $N_m(W)=\binom Wm P_m(W)$ and $\Lambda_m=2^m-m-1$.

\begin{theorem}\label{thm:main-asymptotic}
Suppose $m\ge3$ has at most two distinct prime factors.  As $W\to\infty$,
\[
 P_m(W)=\delta_m+\binom m2\frac{\delta_m}{W}+O_m(r_m(W)),
 \qquad
 r_m(W)=
 \begin{cases}
 W^{-2}\log W,&m=3,4,\\
 W^{-2},&m\ge5.
 \end{cases}
\]
Consequently
\[
 N_m(W)=\frac{\delta_m}{m!}W^m+O_m(W^m r_m(W)).
\]
There is no term of order $W^{m-1}$ in this count.  For $m\ge5$, the
following explicit estimate holds for every integer $W\ge m$:
\begin{equation}\label{eq:intro-effective}
 \left|N_m(W)-\frac{\delta_m}{m!}W^m\right|
 \le\frac{\Lambda_m\mathcal M_m(2)}{m!}W^{m-2}.
\end{equation}
\end{theorem}

Translation invariance cancels the linear error in the count.
The term of order $1/W$ in the probability comes from sampling
without replacement. The next term depends on how the right
endpoint of the interval cuts across the residue classes.
Both error bounds are sharp (Theorem~\ref{thm:sharp-window}).
For $m=6$, Theorem~\ref{thm:main-moments} gives
$\mathcal M_6(2)=110/91$, so \eqref{eq:intro-effective} becomes
\[
 \left|N_6(W)-\frac{937}{37810080}W^6\right|
 \le\frac{209}{2184}W^4\qquad(W\ge6).
\]

The two exceptional sizes have $\sigma_m=2$. At this exponent the
second moment of the modulus diverges, and many digit positions
can contribute to the error on the same scale. We can determine
how large their combined effect can be, and how often it occurs.

For $m\ge3$ and $W\ge m$, with natural logarithms, put
\[
 E_m(W)=P_m(W)-\delta_m-\binom m2\frac{\delta_m}{W},
 \qquad Y_m(W)=\frac{W^2E_m(W)}{\log W}.
\]

\begin{samepage}
\begin{theorem}[Three and four points]\label{thm:critical}
For $m=3,4$ the set of all subsequential limits of $Y_m(W)$
as $W\to\infty$ and its limit in probability when $W$ is
uniform on $\{m,\ldots,X\}$ and $X\to\infty$ are as follows.
\[
\begin{array}{c|c|c}
 m & \text{Subsequential limits} & \text{Limit in probability}\\ \hline
 3 & [-1/(2\log3),\,0] & -1/(3\log3)\\[2pt]
 4 & [-2/(3\log2),\,0] & -1/(2\log2)
\end{array}
\]
\end{theorem}
\end{samepage}
For example, $P_3(W)$ tends to $1/4$. For almost all lengths
the error after subtracting $1/4+3/(4W)$ has leading term
$-(\log W)/(3W^2\log3)$. Along powers of three the logarithmic
term disappears. The randomness in the last column concerns only
the length $W$. The probability $P_m(W)$ has already averaged
over the choice of the set.

Sections~\ref{sec:complement}--\ref{sec:expansions} derive the exact
formulas, first for a random sequence of digits. Section~\ref{sec:window}
passes to integer intervals and describes the critical errors by
sums over digits.
Section~\ref{sec:foundation-ordering} bounds the contribution of
nonzero gaps to $\rho_m$. Section~\ref{sec:examples} illustrates the
formulas, including the distinction between a cyclic count and a
count in an interval of the same length. The appendices give
computational checks and two further proofs of the recursion.

\section{Cyclotomic preliminaries}\label{sec:complement}

Write $G_N=\mathbb Z/N\mathbb Z$, let $\Phi_s$ be the $s$th
cyclotomic polynomial, and write $v_p(n)$ for the exponent of $p$ in $n$.
The mask of a finite set $A$ of nonnegative integers is
$A(X)=\sum_{a\in A}X^a$. Translation does not change its cyclotomic
divisors. A positive integer $a$ is a \emph{selected $p$-level} if
$\Phi_{p^a}\mid A(X)$; let $S_A$ be the set of all selected prime powers.
The Coven--Meyerowitz conditions are
\[
 \mathrm{(T1)}\quad A(1)=\prod_{s\in S_A}\Phi_s(1),\qquad
 \mathrm{(T2)}\quad
 \Phi_{s_1\cdots s_k}\mid A(X)
 \ \text{for selected powers of distinct primes}.
\]
By \cite[Theorems~A, B1 and B2]{CM99}, these conditions characterize
integer tiles of the cardinalities considered here. For $|A|=p^e$,
this means that there are exactly $e$ selected $p$-levels; for
$|A|=p^\alpha q^\beta$, it means that the selected sets $I,J$ have
sizes $\alpha,\beta$ and that all $\Phi_{p^a q^b}$, $a\in I$, $b\in J$,
also divide the mask.

We use two standard consequences in this notation. A nonnegative
integer mask $U$ of mass $m=U(1)$ has at most $v_p(m)$ selected
$p$-levels, since $\Phi_{p^a}(1)=p$ \cite[Lemma~1.1(4)]{CM99}.
We call this bound its \emph{capacity} at $p$.
Furthermore, $\Phi_{p^a}\mid U$ precisely when, for each
$0\le r<p^{a-1}$, the coefficient sums in the classes
$r+dp^{a-1}\pmod{p^a}$ are equal for $0\le d<p$;
see \cite[Lemma~2.3]{FFS2016}.

\subsection{Canonical configurations}
Let $\mathcal P$ contain one or two primes. For each $p\in\mathcal P$,
choose a nonempty finite set $I_p$ of $\alpha_p$ selected levels and put
\[
 S=(I_p)_{p\in\mathcal P},\qquad
 u_p=\max I_p,\qquad
 m=\prod_p p^{\alpha_p},\qquad n=n(S)=\prod_p p^{u_p}.
\]
Let $\mathcal D(S)$ consist of the products
$\prod_{p\in H}p^{a_p}$, where $\varnothing\ne H\subseteq\mathcal P$
and $a_p\in I_p$. The standard common complement is the subset
$B_S\subseteq G_n$ with mask
\begin{equation}\label{eq:common-complement}
 B_S(X)=
 \prod_{p\in\mathcal P}
 \prod_{\substack{1\le t\le u_p\\t\notin I_p}}
 \left(\sum_{d=0}^{p-1}X^{d(n/p^{u_p})p^{t-1}}\right)
 \pmod{X^n-1}.
\end{equation}
It contains zero and has $n/m$ elements. The construction in
\cite[proof of Theorem~A and the following remarks]{CM99},
together with its Lemma~1.3, gives the following criterion: a
nonnegative integer mask $U$ of mass $m$ vanishes at the primitive
roots of every order in $\mathcal D(S)$ if and only if
\[
 U(X)B_S(X)\equiv1+X+\cdots+X^{n-1}\pmod{X^n-1}.
\]
These conditions force the coefficients of $U$ modulo $X^n-1$ to be
$0$ or $1$. Thus an integer tile with selected levels $S$ has distinct
residues modulo $n(S)$ and tiles with $B_S+n(S)\mathbb Z$.
Conversely, any choice of integer representatives of such a residue
set tiles with the same complement.

We call these $m$-element residue sets \emph{canonical configurations}
and denote their number by $c(S)$. Capacity makes their selected
levels exactly $S$. Independent uniform sampling of $m$ labelled
residues gives the mass
\begin{equation}\label{eq:canonical-mass}
 \mu(S)=\frac{m!\,c(S)}{n(S)^m}.
\end{equation}

For arbitrary $M$, let $T(M,m)$ count the $m$-element tiles of $G_M$.
By \cite[Lemma~2.1(2)]{CM99}, the selected prime-power levels of the
two factors in a tiling partition those dividing $M$; hence
$n(S)\mid M$. Each canonical residue has $M/n(S)$ possible lifts,
and distinct canonical residues lift independently. Therefore
\begin{equation}\label{eq:finite-lifting}
 T(M,m)=\sum_{n(S)\mid M}\left(\frac{M}{n(S)}\right)^m c(S).
\end{equation}
The sum is empty if $m\nmid M$. This cyclic count differs from the
integer-window count: for example, $\{0,2\}$ tiles $\mathbb Z$ but
does not tile $G_6$.

\subsection{The digit model}\label{sec:digit-model}
Each of $m$ labelled points receives independent uniform base-$p$
digits for every prime $p\mid m$, equivalently independent Haar
coordinates in $\prod_{p\mid m}\mathbb Z_p$. For a list $S$ with
$|I_p|=v_p(m)$, let $E_S$ be the event that the residues modulo $n(S)$
form a canonical configuration. Its probability is $\mu(S)$.
The events are disjoint: at a common multiple of two proposed moduli,
the mask has mass $m$, so capacity forces their selected lists to agree.
Their union has probability
\begin{equation}\label{eq:digit-series}
 d_m=m!\sum_S\frac{c(S)}{n(S)^m}.
\end{equation}
Theorem~\ref{thm:window} will identify $d_m$ with $\delta_m$.

\section{Exact counting and probability formulas}
\subsection{Prime powers}\label{sec:prime-powers}
Fix a prime $p$, an integer $e\ge1$, and $m=p^e$.
For $I=\{a_1<\cdots<a_e\}$ put $a_0=0$ and
$g_i=a_i-a_{i-1}-1$. The standard $p$-homogeneous description
\cite[Theorem~4.2]{FFS2016} says that a canonical configuration branches
fully at the levels in $I$ and has a single child at every other level.
At the start of gap $i$ there are $p^{i-1}$ prefixes, one
for each earlier sequence of branch choices. Each prefix independently
chooses a word of length $g_i$. Full branching at level $a_i$ then
determines all children. The tree can be recovered from its leaves,
so there is no multiplicity in this count. Thus
\begin{equation}
 c(I)=\prod_{i=1}^{e}(p^{g_i})^{p^{i-1}},
 \qquad n(I)=p^{e+\sum_i g_i}.
 \label{eq:prime-fixed-gap}
\end{equation}
This count can also be read from Zhukov's construction of tiling
pairs~\cite[Proposition~4]{Zhukov2013}. Hu, Wang, Wang, and Zhu
\cite[Corollary~5.3, equation~(5.4)]{HWWZ2026} enumerate the
complements of a fixed prime-power tile. To recover
\eqref{eq:prime-fixed-gap}, fix the standard complement $B_S$ at
$N=p^{a_e}$. Its branching levels are the omitted positions
$\nu_1<\cdots<\nu_s$. Their normalized difference gcds are one, and
$\nu_j-j=i-1$ whenever $a_{i-1}<\nu_j<a_i$. For $s=0$ the complement
is a singleton and the count is one.

\begin{proof}[Proof of Theorem~\ref{thm:main-prime}]
By \eqref{eq:digit-series} and \eqref{eq:prime-fixed-gap},
\[
 d_m=\frac{m!}{m^m}
 \sum_{g_1,\ldots,g_e\ge0}
 \prod_{i=1}^{e}p^{(p^{i-1}-m)g_i}
 =\frac{m!}{m^m}\prod_{i=1}^{e}(1-p^{p^{i-1}-m})^{-1}.
\]
Theorem~\ref{thm:window} identifies this probability with $\delta_m$.
\end{proof}

\subsection{Two primes: the counting recurrence}
\label{sec:recurrence}

Retain $p,q,\alpha,\beta,I,J$ from Theorem~\ref{thm:main-two}.
The recurrence also allows empty level sets: set $\max\varnothing=0$,
omit empty prime directions, and give a configuration for $(I,J)$
cardinality $p^{|I|}q^{|J|}$. Write $\mathcal D(I,J)=\mathcal D(S)$
and $B_{I,J}=B_S$ for the associated orders and common complement.

If $I,J\ne\varnothing$ and $1\notin I\cup J$, capacity excludes
$\Phi_p$ and $\Phi_q$ from the mask of a canonical configuration.
Translate a point to zero and apply the two-prime decomposition of
Sands~\cite{Sands79} in the form of \cite[Lemma~3.3]{CM99}.
Translating back places the configuration in one residue class modulo $p$ or $q$.

\subsubsection{The recurrence}

Define
\[
 I^- =\{a-1:a\in I, a>1\},\qquad
 J^- =\{b-1:b\in J, b>1\}.
\]
The following count applies the decomposition and slicing of
\cite[Lemma~2.5 and Section~4]{CM99}.

\begin{proposition}
\label{prop:recurrence}
The numbers $c(I,J)$ are determined by the following rules:
\begin{align}
 c(\varnothing,\varnothing)&=1, \label{eq:base}\\
 c(I,J)&=c(I^-,J)^p &&(1\in I), \label{eq:p-selected}\\
 c(I,J)&=c(I,J^-)^q &&(1\in J), \label{eq:q-selected}\\
 c(I,\varnothing)&=p\,c(I^-,\varnothing)
       &&(I\ne\varnothing, 1\notin I), \label{eq:p-only}\\
 c(\varnothing,J)&=q\,c(\varnothing,J^-)
       &&(J\ne\varnothing, 1\notin J), \label{eq:q-only}\\
 c(I,J)&=p\,c(I^-,J)+q\,c(I,J^-)\notag\\
       &\quad-pq\,c(I^-,J^-)
       &&(I,J\ne\varnothing, 1\notin I,J). \label{eq:both-unselected}
\end{align}
If $1\in I$ and $1\in J$, rules \eqref{eq:p-selected} and \eqref{eq:q-selected} both give
$c(I^-,J^-)^{pq}$.
\end{proposition}
\begin{proof}
A selected first digit splits a configuration into independent
slices. A missing first digit allows contraction only when the
configuration is constant in that digit. When both digits are
missing, a configuration can admit both contractions, so we must
count the overlap.
Suppose $1\in I$. Then every element of $B_{I,J}$ is divisible by $p$, so the tiling
$A\oplus B_{I,J}=G_n$ splits into the $p$ tilings
\[
 A_r\oplus(B_{I,J}/p)=G_{n/p},\qquad
 A_r=\{(a-r)/p:a\in A,\ a\equiv r\pmod p\},\quad 0\le r<p.
\]
Dividing the exponents in \eqref{eq:common-complement} by $p$ shows that $B_{I,J}/p=B_{I^-,J}$.
Conversely, any $p$ canonical configurations $A_0,\ldots,A_{p-1}$ for $(I^-,J)$ give the
canonical configuration $A=\bigcup_{r}(r+pA_r)$ for $(I,J)$. This proves \eqref{eq:p-selected}.
Interchanging $p$ and $q$ proves \eqref{eq:q-selected}.

If $I\ne\varnothing$, $J=\varnothing$ and $1\notin I$, the homogeneous-tree
description \cite[Theorem~4.2]{FFS2016} places all elements of $A$
in the same lowest base-$p$ digit $r$. There are $p$ choices
for $r$, and removing this digit lowers every level of $I$ by one. This proves
\eqref{eq:p-only}. The corresponding argument in base $q$ proves \eqref{eq:q-only}.

Finally let $I,J\ne\varnothing$ and $1\notin I\cup J$. Let $E_p$ be the set of canonical
configurations contained in a single residue class modulo $p$, and let $E_q$ denote those
contained in a single residue class modulo $q$. By the cited two-prime decomposition, every canonical configuration lies in
$E_p\cup E_q$. For $A\in E_p$, write $A=r+pA'$. Put $\zeta_t=e^{2\pi\mathrm i/t}$.
For every $t\ge1$,
\[
 A(\zeta_t)=\zeta_t^r A'(\zeta_t^p),
\]
and $\zeta_t^p$ has order $t/p$ if $p\mid t$ and order $t$ otherwise. Since every element
of $I$ is at least $2$, this shows that $A$ is canonical for $(I,J)$ if and only if $A'$ is
canonical for $(I^-,J)$. Hence $|E_p|=p\,c(I^-,J)$, and similarly $|E_q|=q\,c(I,J^-)$.
The configurations in $E_p\cap E_q$ lie in a single residue class modulo $pq$, and the same
argument with $A=r+pqA'$ gives $|E_p\cap E_q|=pq\,c(I^-,J^-)$. Inclusion--exclusion gives
\eqref{eq:both-unselected}.

Each rule lowers the sum of the elements of $I$ and $J$, so the rules determine $c(I,J)$
starting from \eqref{eq:base}.
\end{proof}

The splitting step in Proposition~\ref{prop:recurrence} has two further
descriptions. Fourier inversion on the lowest digit gives each slice the
same remaining spectrum. In the Haar model, conditioning on the labels in
each slice gives independent samples at those same remaining levels.
Appendix~\ref{app:alternate-recurrence} gives both derivations.

\subsubsection{The gap polynomial}

Put $a_0=b_0=0$, and define the gap lengths and the variables
\[
 g_i=a_i-a_{i-1}-1,\quad h_j=b_j-b_{j-1}-1,
 \qquad P_i=p^{g_i},\quad Q_j=q^{h_j}.
\]
The canonical modulus is
\begin{equation}
 n=m\prod_{i=1}^{\alpha}P_i\prod_{j=1}^{\beta}Q_j.
 \label{eq:modulus}
\end{equation}
\begin{theorem}
\label{thm:gap-polynomial}
Define integer-coefficient polynomials $D_{ij}$, for
$1\leq i\leq\alpha+1$ and $1\leq j\leq\beta+1$, by
\begin{align}
 D_{\alpha+1,\beta+1}&=1, \notag\\
 D_{i,\beta+1}&=\prod_{k=i}^{\alpha}P_k^{p^{k-i}},\qquad
 D_{\alpha+1,j}=\prod_{\ell=j}^{\beta}Q_\ell^{q^{\ell-j}},
 \label{eq:boundaries}\\
 D_{ij}&=P_iD_{i+1,j}^{p}+Q_jD_{i,j+1}^{q}
                  -P_iQ_jD_{i+1,j+1}^{pq}\qquad(i\leq\alpha,j\leq\beta).
 \label{eq:polynomial-recursion}
\end{align}
Then $C_{\alpha,\beta}=D_{11}$ satisfies
\begin{equation*}
 c(I,J)=C_{\alpha,\beta}(p^{g_1},\ldots,p^{g_\alpha};
                                  q^{h_1},\ldots,q^{h_\beta}).
\end{equation*}
More generally, $D_{ij}$ evaluated at the gap variables is the number of canonical
configurations, with $p^{\alpha-i+1}q^{\beta-j+1}$ elements, for the level sets obtained from
$\{a_i,\ldots,a_\alpha\}$ and $\{b_j,\ldots,b_\beta\}$ by subtracting $a_{i-1}$ and $b_{j-1}$.
\end{theorem}
\begin{proof}
We prove the more general statement. If only $p$-levels remain, the configuration is
determined by a common string of $g_i$ digits, which gives the factor $P_i$, followed by
$p$ independent configurations for the remaining levels; this gives the formula for
$D_{i,\beta+1}$. Interchanging the prime directions gives $D_{\alpha+1,j}$.
If no levels remain, the group and the
configuration are both trivial.

For the two-prime step, fix the later gaps and let $c(x,y)$ be the count when the first
gaps have lengths $x$ and $y$. For $x,y\geq1$, \eqref{eq:both-unselected} reads
\[
 c(x,y)=pc(x-1,y)+qc(x,y-1)-pqc(x-1,y-1).
\]
Equivalently, $f(x,y)=p^{-x}q^{-y}c(x,y)$ satisfies
$f(x,y)-f(x-1,y)-f(x,y-1)+f(x-1,y-1)=0$, and summing this over $1\le x'\le x$,
$1\le y'\le y$ gives
\begin{equation}
 c(x,y)=p^xc(0,y)+q^yc(x,0)-p^xq^yc(0,0)
 \label{eq:rectangle}
\end{equation}
for all $x,y\ge0$. We now induct on the number of remaining levels. By
\eqref{eq:p-selected}, \eqref{eq:q-selected} and the induction hypothesis,
\[
 c(0,y)=D_{i+1,j}^{p},\qquad
 c(x,0)=D_{i,j+1}^{q},\qquad
 c(0,0)=D_{i+1,j+1}^{pq},
\]
where $Q_j=q^y$ in the first expression and $P_i=p^x$ in the second.
Substituting these into \eqref{eq:rectangle} with $x=g_i$ and $y=h_j$ gives
\eqref{eq:polynomial-recursion}.
\end{proof}

We write the expansion of $C_{\alpha,\beta}$ into monomials as
\begin{equation}
 C_{\alpha,\beta}=
 \sum_{\boldsymbol u,\boldsymbol v}a_{\boldsymbol u,\boldsymbol v}
       \prod_{i=1}^{\alpha}P_i^{u_i}\prod_{j=1}^{\beta}Q_j^{v_j}.
 \label{eq:expansion}
\end{equation}
Some coefficients $a_{\boldsymbol u,\boldsymbol v}$ are negative.

\begin{proof}[Proof of the degree bounds in Theorem~\ref{thm:main-two}]
We prove more generally that
\[
 1\leq u_k\leq p^{k-i}q^{\beta-j+1},\qquad
 1\leq v_\ell\leq q^{\ell-j}p^{\alpha-i+1}
\]
for the variables $P_k$ ($k\ge i$) and $Q_\ell$ ($\ell\ge j$) of every monomial of $D_{ij}$,
by induction using \eqref{eq:polynomial-recursion}. For the boundary polynomials
\eqref{eq:boundaries} these bounds can be read off. For $k>i$, the three terms of
\eqref{eq:polynomial-recursion} contain $P_k$ with exponent at most
\[
 p\bigl(p^{k-i-1}q^{\beta-j+1}\bigr),\quad
 q\bigl(p^{k-i}q^{\beta-j}\bigr),\quad
 pq\bigl(p^{k-i-1}q^{\beta-j}\bigr),
\]
and each of these equals $p^{k-i}q^{\beta-j+1}$. The variable $P_i$ has exponent $1$ in the
first and third terms and at most $q\cdot q^{\beta-j}$ in the second. Interchanging $(p,i,k)$ with $(q,j,\ell)$ gives the bounds for the $Q$ variables. Every monomial of each of the three terms contains every remaining
variable, and collecting terms can only remove monomials. Taking $i=j=1$ proves the stated degree bounds.
\end{proof}

\subsubsection{The probability formula}

\begin{proof}[Proof of the probability formula in Theorem~\ref{thm:main-two}]
By \eqref{eq:canonical-mass} and \eqref{eq:digit-series},
\[
 d_m=B_m\sum_{\boldsymbol g,\boldsymbol h\geq0}
 C_{\alpha,\beta}(p^{\boldsymbol g};q^{\boldsymbol h})
 p^{-m\sum_i g_i}q^{-m\sum_j h_j}.
\]
Expand the polynomial of Theorem~\ref{thm:gap-polynomial} as in \eqref{eq:expansion}.
Since $u_i,v_j<m$, the series $\sum_{g\ge0}p^{(u_i-m)g}=(1-p^{u_i-m})^{-1}$
and their $q$-analogues converge. Summing each monomial gives \eqref{eq:probability-formula}
for $d_m$, and Theorem~\ref{thm:window} gives $\delta_m=d_m$.
\end{proof}

The summation is linear on monomials. For instance, the images of $P_i$ and $P_i^2$
are $(1-p^{1-m})^{-1}$ and $(1-p^{2-m})^{-1}$, respectively.

For the cyclic count, write $M=hp^bq^c$ with $(h,pq)=1$ and let
\[
 H_L(z_0,\ldots,z_s)=
 \sum_{\substack{t_0+\cdots+t_s=L\\t_i\geq0}}
          \prod_{i=0}^s z_i^{t_i}
\]
be the complete homogeneous polynomial of degree $L$, with $H_L=0$ for $L<0$.

\begin{proposition}
\label{prop:finite-period}
The number $T(M,m)$ of $m$-element tiles of $G_M$ is
\[
 T(M,m)=h^m\sum_{\boldsymbol u,\boldsymbol v}
 a_{\boldsymbol u,\boldsymbol v}
 H_{b-\alpha}(p^m,p^{u_1},\ldots,p^{u_\alpha})
 H_{c-\beta}(q^m,q^{v_1},\ldots,q^{v_\beta}).
\]
\end{proposition}
\begin{proof}
By \eqref{eq:finite-lifting}, we sum $(M/n(I,J))^m c(I,J)$ over the level sets
with $a_\alpha\le b$ and $b_\beta\le c$.
Insert \eqref{eq:expansion} and \eqref{eq:modulus}, and put $t_0=b-\alpha-\sum_i g_i$.
The $p$-part of a monomial is then $p^{mt_0+\sum_i u_i g_i}$, summed over all nonnegative
$t_0,g_1,\ldots,g_\alpha$ with sum $b-\alpha$, which is the first factor $H_{b-\alpha}$.
The $q$-part gives the second factor, and the part prime to $pq$ gives $h^m$.
If $b<\alpha$ or $c<\beta$, both sides are zero.
\end{proof}

\begin{corollary}\label{cor:spectral-count}
Let $p,q$ be distinct primes, $M=p^bq^c$ and $m=p^\alpha q^\beta$ with $\alpha,\beta\ge1$.
Proposition~\ref{prop:finite-period} with $h=1$ counts each $m$-element spectral subset of $G_M$ once.
\end{corollary}
\begin{proof}
A set $A\subseteq G_M$ is spectral if $\ell^2(A)$ has an orthogonal basis of
restrictions of characters of $G_M$. For this $M$, Fan and Kiss~\cite[Corollary~1.4]{FK2026}
show that the nonempty spectral subsets of $G_M$ are precisely its tiles.
\end{proof}

\section{Expansions of the gap polynomial}
\label{sec:expansions}

The recurrence is convenient for evaluation. To sum over all gap
lengths it is useful to know which terms it produces. We first
collect branches with the same multiplicities, retaining the signs
from inclusion--exclusion. With just one selected $q$-level we can
instead combine the overlapping alternatives before expanding.
This gives a sum of positive contributions.

\subsection{An array formula}

Repeated substitution in \eqref{eq:polynomial-recursion} expands $D_{11}$ over rooted
trees with distinguished child positions, whose vertices record occurrences of the
polynomials $D_{ij}$. At an interior
cell $(i,j)$, the three summands give three possible branching types. We record their
numbers by $x_{ij},y_{ij},z_{ij}$; the total number of occurrences arriving at the cell
is $N_{ij}$. Grouping the expansion trees by these counts gives the following array formula.

Fix distinct primes $p,q$, positive integers $\alpha,\beta$, and
$m=p^\alpha q^\beta$. Set
\[
 \mathcal G=\{1,\ldots,\alpha\}\times\{1,\ldots,\beta\},
 \qquad K_{ij}=p^{i-1}q^{j-1}.
\]
Choose integer arrays $x=(x_{ij}),y=(y_{ij}),z=(z_{ij})$ on
$\mathcal G$, with each entry between $0$ and $K_{ij}$, and set
entries with a zero index equal to zero. Define
\begin{equation}
 N_{ij}=\mathbf 1_{(i,j)=(1,1)}
       +p x_{i-1,j}+q y_{i,j-1}+pq z_{i-1,j-1}.
 \label{eq:incoming}
\end{equation}
Let $\mathcal F_{\alpha,\beta}(p,q)$ be the finite set of these arrays
satisfying
\begin{equation}
 x_{ij}+y_{ij}+z_{ij}=N_{ij}\qquad((i,j)\in\mathcal G).
 \label{eq:balance}
\end{equation}
For $F=(x,y,z)\in\mathcal F_{\alpha,\beta}(p,q)$, put
\begin{equation*}
 W(F)=(-1)^{\sum_{(i,j)\in\mathcal G}z_{ij}}
       \prod_{i=1}^{\alpha}\prod_{j=1}^{\beta}
                  \frac{N_{ij}!}{x_{ij}!y_{ij}!z_{ij}!},
\end{equation*}
and
\begin{equation}
 \begin{aligned}
 U_i(F)={}&\sum_{j=1}^{\beta}(x_{ij}+z_{ij})
       +q\sum_{r=1}^{i}p^{i-r}y_{r,\beta}
       +q\sum_{r=1}^{i-1}p^{i-r}z_{r,\beta},\\
 V_j(F)={}&\sum_{i=1}^{\alpha}(y_{ij}+z_{ij})
       +p\sum_{s=1}^{j}q^{j-s}x_{\alpha,s}
       +p\sum_{s=1}^{j-1}q^{j-s}z_{\alpha,s}.
 \end{aligned}
 \label{eq:exponents}
\end{equation}
Here $U_i(F)$ and $V_j(F)$ are the exponents of $P_i$ and $Q_j$ in the expansions
represented by $F$. The first sums record contributions at interior cells, and the
remaining sums account for the forced boundary branches.

\begin{theorem}
\label{thm:array-sum}
For distinct primes $p,q$ and integers $\alpha,\beta\ge1$, and $m=p^\alpha q^\beta$,
\begin{equation}
 \delta_m=\frac{m!}{m^m}
   \sum_{F\in\mathcal F_{\alpha,\beta}(p,q)} W(F)
     \prod_{i=1}^{\alpha}\frac{1}{1-p^{U_i(F)-m}}
     \prod_{j=1}^{\beta}\frac{1}{1-q^{V_j(F)-m}}.
 \label{eq:explicit-probability}
\end{equation}
Every array in the sum satisfies
\begin{equation*}
 1\le U_i(F)\le p^{i-1}q^\beta<m,\qquad
 1\le V_j(F)\le p^\alpha q^{j-1}<m.
\end{equation*}
\end{theorem}
\begin{proof}
A tree remembers the order of the branches, but its monomial
depends only on how often each branch occurs at each cell.
We count the trees giving the same array and then bound its
exponents by following paths from the root. The three types are
\[
 \begin{array}{c|c|c}
 \text{type}&\text{weight}&\text{children}\\ \hline
 x&P_i&p\text{ occurrences at }(i+1,j)\\
 y&Q_j&q\text{ occurrences at }(i,j+1)\\
 z&-P_iQ_j&pq\text{ occurrences at }(i+1,j+1).
 \end{array}
\]
On the boundary we use only type $x$ at $(i,\beta+1)$, $i\le\alpha$, and only type $y$ at
$(\alpha+1,j)$, $j\le\beta$; this reproduces \eqref{eq:boundaries}. The leaves are the
occurrences of $D_{\alpha+1,\beta+1}=1$. Each step increases $i$ or $j$, so the trees are finite.

Let $x_{ij},y_{ij},z_{ij}$ be the numbers of vertices of each type at an interior cell $(i,j)$.
These numbers satisfy \eqref{eq:incoming} and \eqref{eq:balance}. Conversely, given an array in
$\mathcal F_{\alpha,\beta}(p,q)$, treat the cells in order of increasing $i+j$. The earlier cells
produce $N_{ij}$ distinguished vertices at $(i,j)$, and their types can be chosen in
$N_{ij}!/(x_{ij}!y_{ij}!z_{ij}!)$ ways. The boundary vertices then continue in only one way.
Hence the trees with a given array have total coefficient $W(F)$.

Let $\rho_i$ and $\sigma_j$ be the numbers of vertices at $(i,\beta+1)$ and $(\alpha+1,j)$.
Counting the edges that enter these cells gives
\[
 \begin{aligned}
 \rho_i&=p\rho_{i-1}+q y_{i,\beta}+pq z_{i-1,\beta},&\rho_0&=0,\\
 \sigma_j&=q\sigma_{j-1}+p x_{\alpha,j}+pq z_{\alpha,j-1},&\sigma_0&=0.
 \end{aligned}
\]
For instance, expanding the first recurrence gives
\[
 \rho_i=q\sum_{r=1}^{i}p^{i-r}y_{r,\beta}
        +q\sum_{r=1}^{i-1}p^{i-r}z_{r,\beta}.
\]
Each internal type $x$ or $z$ at row $i$ contributes one factor $P_i$,
and each of the $\rho_i$ boundary occurrences contributes another.
This gives $U_i(F)$ in \eqref{eq:exponents}; counting contributions to $Q_j$ from
column $j$ and its $\sigma_j$ boundary vertices gives $V_j(F)$. Boundary vertices have coefficient $1$, so they only affect the exponents.

For the bounds, give each vertex at $(i,j)$ the mass $s_{ij}=p^{\alpha-i+1}q^{\beta-j+1}$.
The mass of a vertex is the sum of the masses of its children, the root has mass $m$, and
each leaf has mass $1$. No vertex at $(i,j)$ is a descendant of another, so their total
mass is at most $m$; hence $N_{ij}\le m/s_{ij}=K_{ij}$. At the boundary this argument gives
$\rho_i\le p^{i-1}q^\beta$ and $\sigma_j\le p^\alpha q^{j-1}$. In particular
$\mathcal F_{\alpha,\beta}(p,q)$ contains every array that occurs.

Now fix $i\le\alpha$ and consider the vertices of type $x$ or $z$ in row $i$, including those
on the boundary. After such a vertex the row index increases, so none of them is a descendant
of another, and every path from the root to a leaf passes through exactly one of them.
Each has mass at least $p^{\alpha-i+1}$, which gives
$1\le U_i(F)\le m/p^{\alpha-i+1}=p^{i-1}q^\beta$. Applying this argument to a fixed column gives the bound for $V_j(F)$.
Grouping the trees according to their arrays gives
\begin{equation}
 C_{\alpha,\beta}(\boldsymbol P;\boldsymbol Q)
  =\sum_{F\in\mathcal F_{\alpha,\beta}(p,q)}W(F)
      \prod_iP_i^{U_i(F)}\prod_jQ_j^{V_j(F)}.
 \label{eq:explicit-polynomial}
\end{equation}
Summing over the gaps as in the proof of Theorem~\ref{thm:main-two} gives
\eqref{eq:explicit-probability}.
\end{proof}

For $\alpha=\beta=1$ there are three arrays, one for each term of
\eqref{eq:polynomial-recursion}, and \eqref{eq:explicit-polynomial} becomes
$C_{1,1}=P_1Q_1^p+Q_1P_1^q-P_1Q_1$; compare \eqref{eq:pq-closed}.

\subsection{A formula with positive terms for \texorpdfstring{$p^\alpha q$}{p-alpha q}}
\label{sec:one-axis}

When $\beta=1$, following a $q$-branch exhausts that direction.
Only a $p$-branch can continue the recursion in both directions.
After normalization, the two possibilities are to stop at the current
vertex or to create $p$ ordered children. A profile records how many
vertices continue in each generation. Starting with the root in
generation one, let $k_i$ be the number that continue in generation
$i$. Every vertex in generation $\alpha+1$ is a leaf.

Fix distinct primes $p,q$, an integer $\alpha\geq1$, and
$m=p^\alpha q$. Define
\begin{equation}
 \mathcal K_{p,\alpha}=
 \left\{(k_1,\ldots,k_\alpha)\in\Z_{\geq0}^{\alpha}:
 k_1\leq1,\quad k_i\leq pk_{i-1}\ (2\leq i\leq\alpha)\right\}.
 \label{eq:one-axis-profiles}
\end{equation}
For such a profile, let $n_i$ be the number of vertices in generation $i$ and $d_i$ the
number of leaves in that generation. Let $L$ count all leaves, including those in
generation $\alpha+1$. After restoring the normalization, $e_i$ is the exponent of the
prefactor in $P_i^{e_i}(1-P_i^{1-q})^{d_i}$. These quantities are
\begin{equation*}
 \begin{gathered}
 n_1=1,\qquad n_i=pk_{i-1}\quad(2\leq i\leq\alpha),
 \qquad d_i=n_i-k_i,\\
 e_i=qp^{i-1}-(q-1)k_i,\qquad
 L=1+(p-1)\sum_{i=1}^{\alpha}k_i.
 \end{gathered}
\end{equation*}
For integers $e<m$ and $d\geq0$, define the elementary factor
\begin{equation}
 \mathcal G_m(e,d)=
 \sum_{j=0}^{d}\frac{(-1)^j\binom dj}
 {1-p^{e-m-(q-1)j}}.
 \label{eq:one-axis-factor}
\end{equation}

\begin{theorem}
\label{thm:one-axis}
With this notation,
\begin{equation}
 \delta_{p^\alpha q}
 =B_m\sum_{\boldsymbol k\in\mathcal K_{p,\alpha}}
 \frac{\displaystyle\prod_{i=1}^{\alpha}
       \binom{n_i}{k_i}\mathcal G_m(e_i,d_i)}
      {1-q^{L-m}}.
 \label{eq:one-axis-formula}
\end{equation}
Every summand is positive, and
\begin{equation}
 \begin{gathered}
 0\leq k_i\leq n_i\leq p^{i-1},\qquad
 p^{i-1}\leq e_i\leq qp^{i-1}\leq m/p,\qquad
 1\leq L\leq p^\alpha=m/q,
 \end{gathered}
 \label{eq:one-axis-bounds}
\end{equation}
so all denominators in \eqref{eq:one-axis-factor} and \eqref{eq:one-axis-formula} are positive.
\end{theorem}
\begin{proof}
With only one $q$-level, the subtracted overlap in the recurrence
can be combined with the term that uses up that level. Dividing
out the forced one-prime count then leaves just the choice of
continuing or stopping at each vertex.
Write $Q=Q_1$, $D_i=D_{i,1}$, and
\[
 T_i=\prod_{r=i}^{\alpha}P_r^{p^{r-i}},\qquad
 T_{\alpha+1}=1.
\]
The boundaries in \eqref{eq:boundaries} give
$D_{\alpha+1}=Q$ and $D_{i,2}=T_i=P_iT_{i+1}^p$.
Thus \eqref{eq:polynomial-recursion} becomes
\[
 D_i=P_iD_{i+1}^p+Q(P_i^q-P_i)T_{i+1}^{pq}.
\]
After setting $F_i=D_i/T_i^q$ and $t_i=P_i^{1-q}$, we obtain
\begin{equation}
 F_i=t_iF_{i+1}^p+(1-t_i)Q,\qquad F_{\alpha+1}=Q.
 \label{eq:one-axis-normalized}
\end{equation}

Iterating \eqref{eq:one-axis-normalized} expands $F_1$ over ordered $p$-ary trees of depth at
most $\alpha$. In generation $i$, each vertex either has $p$ children, with weight $t_i$, or is
a leaf, with weight $(1-t_i)Q$; vertices in generation $\alpha+1$ are leaves with weight $Q$.
If generation $i$ has $n_i$ vertices, of which $k_i$ have children, there are
$\binom{n_i}{k_i}$ choices and generation $i+1$ has $pk_i$ vertices. The sequences
$(k_1,\ldots,k_\alpha)$ that occur are those in \eqref{eq:one-axis-profiles}, and the number
of leaves is
\[
 \sum_{i=1}^{\alpha}(n_i-k_i)+pk_\alpha
 =1+(p-1)\sum_{i=1}^{\alpha}k_i=L.
\]
Grouping the trees by $\boldsymbol k$ gives
\begin{equation}
 C_{\alpha,1}
 =T_1^q\sum_{\boldsymbol k\in\mathcal K_{p,\alpha}}
 Q^L\prod_{i=1}^{\alpha}
 \binom{n_i}{k_i}t_i^{k_i}(1-t_i)^{d_i}.
 \label{eq:one-axis-polynomial}
\end{equation}
Since $T_1^q=\prod_iP_i^{qp^{i-1}}$, the factor of each summand that involves $P_i$ is
$P_i^{e_i}(1-P_i^{1-q})^{d_i}$.

The bounds $n_i\leq p^{i-1}$ follow by induction on $i$ from \eqref{eq:one-axis-profiles},
and they imply the bounds on $e_i$ and $L$ in \eqref{eq:one-axis-bounds}. Moreover, every
exponent of $P_i$ in the expansion of $P_i^{e_i}(1-P_i^{1-q})^{d_i}$ satisfies
\[
 p^{i-1}\leq e_i-(q-1)j\leq qp^{i-1}<m
 \qquad(0\leq j\leq d_i),
\]
because the smallest of them is $qp^{i-1}-(q-1)n_i$.

We now sum \eqref{eq:one-axis-polynomial} over the gaps as in the proof of
Theorem~\ref{thm:main-two}. The sum over the $i$th $p$-gap is
\begin{align*}
 &\sum_{g\geq0}p^{(e_i-m)g}
       (1-p^{-(q-1)g})^{d_i}\\
 &\qquad=
 \sum_{j=0}^{d_i}(-1)^j\binom{d_i}{j}
 \sum_{g\geq0}p^{(e_i-m-(q-1)j)g}
 =\mathcal G_m(e_i,d_i).
\end{align*}
Here $(1-p^{-(q-1)g})^{d_i}$ is interpreted as $1$ when $d_i=0$. The series on the left has
nonnegative terms and a positive term at $g=1$, so $\mathcal G_m(e_i,d_i)>0$. The $q$-gap
gives $\sum_{h\geq0}q^{(L-m)h}=(1-q^{L-m})^{-1}$. All sums are finite combinations of
convergent geometric series, which proves \eqref{eq:one-axis-formula}.
\end{proof}

For $\alpha=1$ there are two sequences $\boldsymbol k$, and
\[
 \frac{\delta_{pq}}{B_{pq}}
 =\frac{\mathcal G_{pq}(q,1)}{1-q^{1-pq}}
  +\frac{\mathcal G_{pq}(1,0)}{1-q^{p-pq}},
\]
which expands to the three-term expression \eqref{eq:pq-closed}.

\begin{corollary}
\label{cor:p-squared-q}
For distinct primes $p,q$ and $m=p^2q$,
\begin{equation*}
 \begin{aligned}
 \frac{\delta_m}{B_m}
 ={}&\frac{\mathcal G_m(q,1)\mathcal G_m(pq,0)}{1-q^{1-m}}\\
 &+\mathcal G_m(1,0)\sum_{k=0}^{p}\binom pk
 \frac{\mathcal G_m(pq-(q-1)k,p-k)}
      {1-q^{p+(p-1)k-m}}.
 \end{aligned}
\end{equation*}
The $p+2$ summands are positive.
\end{corollary}
\begin{proof}
For $\alpha=2$, either $k_1=k_2=0$, or $k_1=1$ and $0\leq k_2\leq p$. Inserting these
sequences into \eqref{eq:one-axis-formula} gives the two displayed groups.
\end{proof}

Both expansions avoid storing the complete polynomial. The advantage
of a profile is that each generation is described by a single count,
even when the underlying tree has many vertices.

\section{Comparison with finite intervals}\label{sec:window}
We compare $P_m(W)$ with the digit probability $d_m$ of Section~\ref{sec:digit-model}.
Write $\fall{W}{m}=W(W-1)\cdots(W-m+1)$ for the falling factorial.

\begin{theorem}\label{thm:window}
Fix an integer $m\ge2$ with at most two distinct prime divisors and let $W\ge m$ be an integer.
For each $p\mid m$, choose an integer truncation depth $K_p\ge0$.
Set $N=\prod_{p\mid m}p^{K_p}$ and $r=W\bmod N$. Then
\begin{equation}
 |P_m(W)-d_m|\le
 1-\frac{\fall Wm}{W^m}
 +m\frac{r(N-r)}{NW}
 +\sum_{p\mid m}\min\left\{
       \binom m2 p^{-K_p},\ \binom mp p^{-(p-1)K_p}\right\}.
 \label{eq:quantitative-window}
\end{equation}
In particular $\delta_m$ exists and equals $d_m$.
\end{theorem}
\begin{proof}
We compare the integer sample with independent random digits at
finite depth. A coupling error pays for the unequal sizes of the
residue classes. Beyond that depth a further split is possible only
if enough labels still share a prefix.
Choose $m$ labelled integers independently and uniformly from $\{0,\ldots,W-1\}$. Conditional
on the event that they are distinct, the set they form is a uniform $m$-element subset, and
this event has probability $\fall Wm/W^m$. Hence replacing $P_m(W)$ by the probability that
the $m$ integers are distinct and form a tile changes it by at most $1-\fall Wm/W^m$.

Modulo $N$, there are $r$ residue classes with $\lfloor W/N\rfloor+1$ elements in the window
and $N-r$ classes with $\lfloor W/N\rfloor$ elements, so the residue of one uniform integer is
at total variation distance $r(N-r)/(NW)$ from the uniform distribution on $G_N$. We couple,
independently for each label, the residue of the integer with a uniform residue modulo $N$
so that they differ with this probability. By the Chinese remainder theorem, a uniform residue modulo $N$ consists of
independent uniform base-$p$ digits in positions $0,\ldots,K_p-1$, and we add independent
higher digits to obtain the digit model. The residues differ for some label with probability
at most $m\,r(N-r)/(NW)$.

For $p\mid m$, let $E_p$ be the event that some $p$ labels in the Haar sample have the
same residue modulo $p^{K_p}$. This event implies a collision between two labels. Union bounds over
pairs and over $p$-element sets of labels give
\[
 \Pr(E_p)\le\min\left\{\binom m2p^{-K_p},\ \binom mp p^{-(p-1)K_p}\right\}.
\]
Suppose that the residues match for every label and no $E_p$ occurs. Each cluster after
depth $K_p$ has fewer than $p$ elements, so neither sample can have a selected $p$-level
above $K_p$. By the capacity bound, primes not dividing $m$ have no selected levels.
The cyclotomic conditions recalled in Section~\ref{sec:complement} are therefore decided by the common
residues modulo $N$. If these conditions hold, the common-complement criterion
forces the residues modulo $n(S)$ to be distinct. Since $n(S)\mid N$, the integer sample
is also distinct and forms a tile. Conversely, an integer tile satisfies the same
conditions and gives a successful digit sample. Thus the success events agree outside
the residue mismatch event and $\bigcup_{p\mid m}E_p$. The union bound proves
\eqref{eq:quantitative-window}.

Letting $W\to\infty$ with the $K_p$ fixed, and then $K_p\to\infty$, gives $P_m(W)\to d_m$.
\end{proof}

\subsection{The distribution of the canonical modulus}

Use $\mu(S)$, $\mathcal H_m$, $\mathcal M_m$ and $\sigma_m$ as
defined in the Introduction, and put $p_0=P^-(m)$.
Here $f(t)\asymp_m g(t)$ means that their ratio is bounded above and
below by positive constants depending only on $m$ for all sufficiently
large $t$.

The explicit moment formulas of Theorem~\ref{thm:main-moments}
are, for $0\le s<\sigma_m$,
\[
 \mathcal M_{p^e}(s)=(p^e)^s B_{p^e}
       \prod_{i=1}^{e}(1-p^{p^{i-1}+s-p^e})^{-1}
\]
and, for $m=p^\alpha q^\beta$,
\[
 \mathcal M_m(s)=m^s B_m
 \sum_{\boldsymbol u,\boldsymbol v}a_{\boldsymbol u,\boldsymbol v}
 \prod_{i=1}^{\alpha}(1-p^{u_i+s-m})^{-1}
 \prod_{j=1}^{\beta}(1-q^{v_j+s-m})^{-1}.
\]
\begin{proof}[Proof of Theorem~\ref{thm:main-moments}]
Index the gaps by $\nu$, write $z_\nu$ for their primes and $g_\nu$
for their lengths, and let $b_\nu$ be the corresponding degree bound
in Theorem~\ref{thm:main-two}.  In the prime-power case the corresponding
bound is the exact exponent $p^{i-1}$ in
\eqref{eq:prime-fixed-gap}.  Put $D_\nu=m-b_\nu$.  There is exactly one
index $\nu_0$ with $D_{\nu_0}=\sigma_m$: the last gap in the $p_0$
direction.  All other $D_\nu$ are strictly greater than $\sigma_m$.
Indeed, within a prime direction the degree bounds strictly increase
towards $m/p$, and $m/p<m/p_0$ when $p>p_0$.

Let $K_m$ be the sum of the absolute values of the coefficients of the
gap polynomial, and set $K_m=1$ for prime powers.  Since every gap
variable is at least one, the degree bounds imply
\[
 \mu(S)\le B_mK_m\prod_\nu z_\nu^{-D_\nu g_\nu},
 \qquad n(S)=m\prod_\nu z_\nu^{g_\nu}.
\]
For $s<\sigma_m$, this majorant makes the $s$th moment summable.
Expanding the finitely many monomials and summing their geometric
series gives the asserted formulas.

To estimate the tail, first fix all gaps other than $g_{\nu_0}$ and
put $Y=\prod_{\nu\ne\nu_0}z_\nu^{g_\nu}$.  For every $x>0$,
\[
 \sum_{\substack{g\ge0\\p_0^g>x}}p_0^{-\sigma_m g}
 \le\frac{x^{-\sigma_m}}{1-p_0^{-\sigma_m}}.
\]
Apply this with $x=t/(mY)$ and sum over the other gaps.  Their
remaining geometric exponents are $D_\nu-\sigma_m>0$, proving the
upper bound $\mathcal H_m(t)=O_m(t^{-\sigma_m})$.

For the reverse bound, set every other gap equal to zero.  All
selected levels in the other prime direction are then consecutive
from the first level.  Removing those selected levels by
\eqref{eq:q-selected}, or its version with the primes interchanged,
leaves the prime-power formula \eqref{eq:prime-fixed-gap}.
Consequently this one-gap family has
\[
 c(S)=p_0^{(m/p_0)g},\qquad n(S)=mp_0^g,\qquad
 \mu(S)=B_m p_0^{-\sigma_m g}.
\]
For $t\ge m$ its tail is
\[
 \frac{B_m\,p_0^{-\sigma_m(\lfloor\log_{p_0}(t/m)\rfloor+1)}}
      {1-p_0^{-\sigma_m}}
 \ge \frac{B_m m^{\sigma_m}}{p_0^{\sigma_m}-1}t^{-\sigma_m}.
\]
The same positive family makes the $s$th moment diverge whenever
$s\ge\sigma_m$.
\end{proof}

\subsection{An explicit finite-window estimate}

Write $N_m(W)=\binom Wm P_m(W)$ and
$F_m(W)=m!N_m(W)/W^m$.  The known diameter bound for sets satisfying
(T1) and (T2) gives $n(S)\le2\operatorname{diam}(A)$; see
\cite[Section~4]{LabaZakharov2025}.  Thus no successful set in a window
of length $W$ has canonical modulus greater than $2(W-1)$.

\begin{proposition}\label{prop:explicit-window-moment}
Put $\Lambda_m=2^m-m-1$.  For every admissible $m\ge2$ and every
integer $W\ge m$,
\[
 |F_m(W)-\delta_m|
 \le\frac{\Lambda_m}{W^2}\int_0^W2t\mathcal H_m(t)\,dt.
\]
For $m\ge5$, in particular,
\[
 |F_m(W)-\delta_m|\le
       \frac{\Lambda_m\mathcal M_m(2)}{W^2},
\]
equivalently the count bound \eqref{eq:intro-effective}.
\end{proposition}
\begin{proof}
For one modulus the possible lifts of a residue depend on its
position relative to the endpoint. Averaging over translates
makes the first-order effects cancel before we sum over moduli.
For fixed $S$ let $n=n(S)$ and let $\mathcal C_S$ be its canonical
configurations.  Set
\[
 R(a)=\#\{0\le x<W:x\equiv a\pmod n\},\qquad
 \varepsilon_a=nR(a)/W-1.
\]
The common-complement criterion and the capacity bound give the exact
weighted lifting identity
\[
 F_S(W)=m!\sum_{A_0\in\mathcal C_S}\prod_{a\in A_0}\frac{R(a)}W
       =\frac{m!}{n^m}\sum_{A_0\in\mathcal C_S}
                    \prod_{a\in A_0}(1+\varepsilon_a).
\]
Each lift has precisely the selected levels $S$, so these contributions
are disjoint.  Translation invariance of $\mathcal C_S$ and
$\sum_{a\in G_n}\varepsilon_a=0$ imply
\[
 \sum_{A_0\in\mathcal C_S}\sum_{a\in A_0}\varepsilon_a=0.
\]
The contribution $F_S(W)$ is therefore compared with $\mu(S)$ by
terms of degree at least two in the product of $1+\varepsilon_a$.
If $n\le W$, then $|\varepsilon_a|\le n/W\le1$, and the absolute sum
of those terms is at most
$\Lambda_m(n/W)^2$ for each configuration.
If $W<n\le2W$, then $R(a)$ is zero or one and
$|\varepsilon_a|\le1$, so the corresponding bound is $\Lambda_m$.
If $n>2W$, the diameter bound gives $F_S(W)=0$.  As $\Lambda_m\ge1$,
these three cases give the uniform estimate
\[
 |F_S(W)-\mu(S)|
 \le \Lambda_m\mu(S)\min\{(n/W)^2,1\}.
\]
Summing and using the identity
$\min(n,W)^2=\int_0^W2t\,1_{\{t<n\}}\,dt$ proves the first assertion.
For $m\ge5$, Theorem~\ref{thm:main-moments} gives
$\mathcal M_m(2)<\infty$, and the remaining assertions follow.
\end{proof}

\begin{proof}[Proof of Theorem~\ref{thm:main-asymptotic}]
For $m\ge5$, we have $\sigma_m>2$, so
Proposition~\ref{prop:explicit-window-moment} gives
$F_m(W)=\delta_m+O_m(W^{-2})$ and \eqref{eq:intro-effective}.
For $m=3,4$, Theorem~\ref{thm:main-moments} gives
$\mathcal H_m(t)=O_m(t^{-2})$; the same proposition therefore gives
$F_m(W)=\delta_m+O_m(W^{-2}\log W)$.
Since
\[
 F_m(W)=\frac{\fall{W}{m}}{W^m}P_m(W),\qquad
 \frac{\fall{W}{m}}{W^m}
 =1-\frac{\binom m2}{W}+O_m(W^{-2}),
\]
division proves the probability expansion.  The identity
$N_m(W)=W^mF_m(W)/m!$ proves the counting expansion and the absence of
a term of order $W^{m-1}$.
\end{proof}

\subsection{Optimality and second-order fluctuations}
\label{sec:sharp-window}

The conversion from counts to probabilities will be the same in
both regimes. Set $c_m=\binom m2$ and
$\kappa_m=m(m-1)(m+1)(3m-2)/24$. Expanding the finite product gives
\begin{equation}\label{eq:reciprocal-conditioning}
 \begin{gathered}
 \frac{W^m}{\fall{W}{m}}
 =1+\frac{c_m}{W}+\frac{\kappa_m}{W^2}+O_m(W^{-3}),\\
 \kappa_m=\frac12\left[
   \left(\sum_{j=0}^{m-1}j\right)^2+\sum_{j=0}^{m-1}j^2\right].
 \end{gathered}
\end{equation}
Since $P_m(W)=F_m(W)W^m/\fall{W}{m}$,
Theorem~\ref{thm:main-asymptotic} gives, for $m=3,4$,
\begin{equation}\label{eq:scaled-error}
 W^2E_m(W)=W^2(F_m(W)-\delta_m)+O(1).
\end{equation}

\begin{theorem}\label{thm:sharp-window}
For every fixed $m\ge3$ with at most two distinct prime factors,
neither the probability remainder in Theorem~\ref{thm:main-asymptotic}
nor its counting remainder can be replaced by the corresponding
little-$o$ term.  In particular, the logarithmic factor is necessary
for $m=3,4$.
For $m\ge5$, let
$V_k=(\prod_{p\mid m,\ p\ {\rm prime}}p)^k$.  Then
\[
 \lim_{k\to\infty}V_k^2E_m(V_k)=\kappa_m\delta_m,
 \qquad
 \lim_{k\to\infty}(V_k+1)^2E_m(V_k+1)
       =(\kappa_m-c_m)\delta_m.
\]
Consequently, a single constant coefficient of $W^{-2}$ cannot give
a second-order probability expansion for all window lengths.
\end{theorem}

\begin{proof}
For $m\ge5$ the second moment is finite. Choosing a window divisible
by more and more fixed moduli makes all the corresponding residue
counts equal. Increasing its length by one singles out just one
residue in each modulus. These two experiments isolate different
second-order terms. The critical cases will follow from the digit
calculation in Section~\ref{sec:critical}, which is independent of
this theorem.
Recall $F_m(W)=m!N_m(W)/W^m$ and the fixed-level contributions $F_S(W)$
from the proof of Proposition~\ref{prop:explicit-window-moment}.
First suppose $m\ge5$.  That proof gives the uniform bound
\[
 W^2|F_S(W)-\mu(S)|
 \le\Lambda_m n(S)^2\mu(S)
 \qquad(W\ge m).
\]
The right-hand side is summable over $S$ by
Theorem~\ref{thm:main-moments}.  For each fixed $S$, its modulus
$n(S)$ divides $V_k$ once $k$ is sufficiently large, and therefore
$F_S(V_k)=\mu(S)$.

If $n=n(S)$ divides $V_k$ and $W=V_k+1$, every residue modulo $n$
has $(W-1)/n$ representatives in the window, except zero, which has
one additional representative.  Translation invariance implies
\[
 \#\{A_0\in\mathcal C_S:0\in A_0\}
       =\frac{m}{n}|\mathcal C_S|.
\]
Applying the weighted lifting identity separately to configurations
containing and avoiding zero yields the exact equality
\[
 F_S(W)=\mu(S)\left[
       (1-W^{-1})^m+\frac{m}{W}(1-W^{-1})^{m-1}\right].
\]
The expression in brackets is $1-c_mW^{-2}+O_m(W^{-3})$.
Dominated convergence, with the displayed summable bound, gives
\[
 \lim_{k\to\infty}V_k^2(F_m(V_k)-\delta_m)=0,
 \qquad
 \lim_{k\to\infty}(V_k+1)^2(F_m(V_k+1)-\delta_m)
       =-c_m\delta_m.
\]
The two probability limits now follow from
\eqref{eq:reciprocal-conditioning}. The zero-gap configurations
give $\delta_m\ge B_m>0$,
so the first limit is nonzero.  Moreover,
\[
 \lim_{k\to\infty}
 \frac{N_m(V_k+1)-\delta_m(V_k+1)^m/m!}{(V_k+1)^{m-2}}
       =-\frac{c_m\delta_m}{m!}\ne0.
\]
This proves optimality of both orders for $m\ge5$; the distinct
probability limits also prove the final assertion.

For $m=3,4$ use \eqref{eq:scaled-error}. The nonzero endpoints in Theorem~\ref{thm:critical}, proved next,
exclude a little-$o$ bound for both errors, since
$N_m(W)-\delta_mW^m/m!=W^m(F_m(W)-\delta_m)/m!$.
\end{proof}

\subsection{The two critical sizes}\label{sec:critical}
The residue of $W$ modulo $b^j$ determines which classes receive
an extra point. A single periodic function measures the resulting
loss at both critical sizes. For real $x$ and integers $b\ge2$ write
\[
 D(x)=\{x\}(1-\{x\}),\qquad
 S_b(x)=\sum_{j\ge1}D(x/b^j),
\]
where $\{x\}$ is the fractional part. The function $D$ is
$1$-Lipschitz, including across integers. Hence $S_b$ is
$1/(b-1)$-Lipschitz. For $W\ge1$ the terms beyond
$\lfloor\log_b W\rfloor$ sum to $O(1)$ by comparison with a
geometric series. In particular $S_b(W)=O(\log(2W))$.

\begin{lemma}\label{lem:digit-errors}
For $m=3,4$ the error at each length $W\ge m$ satisfies
\begin{equation}\label{eq:critical-sums}
 W^2E_3(W)=-2S_3(W)+O(1),\qquad
 W^2E_4(W)=-3S_2(W)+O(1).
\end{equation}
\end{lemma}
\begin{proof}
For three points a single level separates all the points, so we
can sum its contribution directly. For four points the first
binary split leaves two pairs whose differences have the same
valuation. A recursion over the first split will give the same
function $D$.

\emph{Three points.} For $m=3$, the prime-power description in
Section~\ref{sec:prime-powers} says that, at a selected level $g+1$,
the three points have a common residue modulo $d=3^g$ and occupy
its three different children modulo $3d$.  Write
\[
 W=3dq+hd+t,\qquad 0\le h\le2,\qquad 0\le t<d.
\]
For $t$ of the common residue classes, $h+1$ children contain $q+1$
window points and the other children contain $q$ points.  For the
remaining $d-t$ classes, exactly $h$ children contain $q+1$ points.
The contribution of level $g+1$ is therefore
\[
 t(q+1)^{h+1}q^{2-h}+(d-t)(q+1)^h q^{3-h}.
\]
Put $u=t/d$, $x=(h+u)/3=\{W/(3d)\}$, and denote this count by
$A_d(W)$. Dividing by $d$ and collecting powers of $q$ gives
\[
 \frac{A_d(W)}d=q^3+3xq^2+
           \left(\binom h2+hu\right)q+u\,\mathbf1_{\{h=2\}}.
\]
The cubic and quadratic terms agree with those of $(q+x)^3$.
The difference of the linear coefficients is
\[
 3x^2-\binom h2-hu=\tfrac12\bigl(3D(x)-D(3x)\bigr).
\]
Since $dq=W/3-dx$ and the constant terms are bounded, we obtain
\[
 A_d(W)=\frac{W^3}{27d^2}
 -\frac W6\bigl(3D(W/(3d))-D(W/d)\bigr)+O(d).
\]
Sum over $d=3^g\le W$. The accumulated error is $O(W)$.
For $d>W$ the count vanishes and extending the two displayed
main terms to all powers of three costs another $O(W)$.
As $D(W)=0$, the two digit sums combine to give
\begin{equation}\label{eq:ternary-count}
 N_3(W)=\frac{W^3}{24}-\frac W3 S_3(W)+O(W).
\end{equation}
This proves the first formula by \eqref{eq:scaled-error}.

For comparison, the count can be evaluated exactly when all
ternary digits are one. Take $W_k=(3^k-1)/2$, $k\ge2$.
For $0\le g<k$ one has
\[
 h=1,\qquad q=\frac{3^{k-g-1}-1}{2},\qquad
 t=\frac{3^g-1}{2},\qquad dq+t=\frac{W_k-1}{3}.
\]
Thus $A_d(W_k)=q(q+1)(W_k-1)/3$ for these levels. Higher
levels contribute zero. Summing over $g$ with
$q(q+1)=(9^{k-g-1}-1)/4$ and using
$\delta_3=1/4$ from Theorem~\ref{thm:main-prime} gives
\begin{equation}\label{eq:ternary-sharp-window}
 N_3(W_k)=\frac{W_k^3-(2k+1)W_k+2k}{24},
 \qquad
 E_3(W_k)=\frac{3-k}{2W_k(W_k-2)}.
\end{equation}

\emph{Four points.} Extend $N_4(V)$ to nonnegative
integers $V<4$ by zero.  Let $H_j(V)$ be the number of unordered
pairs $\{a,b\}\subset\{0,\ldots,V-1\}$ with
$v_2(b-a)=j$, where $a<b$.  For $d=2^j$ and
$s=V\bmod 2d$, direct counting of the two children of each residue
class modulo $d$ gives
\[
 H_j(V)=\frac{V^2}{4d}-e_j(V),\qquad
 e_j(V)=\frac{\min\{s,2d-s\}^2}{4d}.
\]
In particular, $0\le H_j(V)\le V^2/(4d)$.  To see the formula
explicitly, write $V=2dq+s$.  The pair count is
$dq^2+sq$ when $0\le s\le d$, and
$dq^2+sq+s-d$ when $d\le s<2d$; these are the two displayed
quadratic expressions after subtraction of $e_j(V)$.

Put $E=\lceil V/2\rceil$ and $O=\lfloor V/2\rfloor$.
By the binary digit description recalled in
Section~\ref{sec:prime-powers}, a four-point tile either has one
parity, or has two points of each parity.  In the latter case the
two pairs, after division by $2$ in their respective parity classes,
must have the same remaining selected level, equivalently the
same valuation of their differences.  These disjoint alternatives give
\[
 N_4(V)=N_4(E)+N_4(O)+\sum_{j\ge0}H_j(E)H_j(O)
 \qquad(V\ge2).
\]
Only finitely many pair counts in this sum are nonzero.
The leading count predicted by $\delta_4=1/7$ is $V^4/168$.
Subtracting the exact count from it will separate the deficit
according to the valuation $j$, without cancellation. Define
$Z(V)=V^4/168-N_4(V)$. Since
$\sum_{j\ge0}4^{-j}=4/3$, rearranging the preceding identity gives
\begin{equation}\label{eq:binary-deficit}
 \begin{split}
 Z(V)={}&Z(E)+Z(O)+\frac{EO(E-O)^2}{42}\\
 &+\sum_{j\ge0}\left[
       \frac{E^2O^2}{16\cdot4^j}-H_j(E)H_j(O)\right].
 \end{split}
\end{equation}
The series is convergent, and every summand is nonnegative by the
upper bound for $H_j$.  As $Z(0)=0$ and $Z(1)=1/168$, induction
on $V\ge2$ proves $Z(V)\ge0$ for every $V\ge0$.

The deficit in the last sum can be evaluated up to $O(V^2)$
uniformly in $V$. Let $\|x\|$ denote the distance to the nearest
integer. The identity
\[
 \|x\|^2=D(x)-\tfrac12D(2x)
\]
follows by considering the two halves of $[0,1]$. Since
$e_j(V)=2^j\|V/2^{j+1}\|^2$ and $D(V)=0$, it follows that
\[
 \sum_{j\ge0}2^{-j}e_j(V)=\tfrac12S_2(V).
\]
Also $\sum_{j\ge0}e_j(E)e_j(O)=O(V^2)$. Indeed each factor is at
most $2^j/4$ for $2^j\le V$, and at most $V^2/(4\cdot2^j)$ for
$2^j>V$. Both resulting sums are geometric. Expanding the products
in \eqref{eq:binary-deficit} therefore yields
\[
 Z(V)=Z(E)+Z(O)+\tfrac18\bigl(O^2S_2(E)+E^2S_2(O)\bigr)+O(V^2).
\]
Here $E$ and $O$ denote the two class sizes. Both digit sums on
the right equal $S_2(V)+O(1)$ by the Lipschitz bound and
$S_2(V/2)=S_2(V)-D(V/2)$. Set $R(V)=Z(V)-V^2S_2(V)/8$.
Upon substitution the coefficient of $S_2(V)$ in the remainder
is $(2(E^2+O^2)-V^2)/8=(E-O)^2/8$. Hence
\[
 R(V)=R(E)+R(O)+O(V^2).
\]
Since $E^2+O^2\le5V^2/8$ for $V\ge2$, induction gives
$R(V)=O(V^2)$. In particular
\begin{equation}\label{eq:binary-count}
 N_4(V)=\frac{V^4}{168}-\frac{V^2}{8}S_2(V)+O(V^2).
\end{equation}
Multiplying the deficit by $-24/V^2$ and using
\eqref{eq:scaled-error} proves the second formula.
\end{proof}

\begin{proof}[Proof of Theorem~\ref{thm:critical}]
The largest loss comes from endpoints whose residues stay away
from the ends of their classes on many scales. In base three
one can stay close to the midpoint on every scale. The doubling
map prevents this in base two.

\emph{Extreme values.}
Write $J=\lfloor\log_b W\rfloor$. In base three $D\le1/4$ gives
$S_3(W)\le J/4+O(1)$. For $W_k=(3^k-1)/2$ the fractional part of
$W_k/3^j$ is $(1-3^{-j})/2$ for $1\le j\le k$.
Thus $S_3(W_k)=k/4+O(1)$, also consistent with
\eqref{eq:ternary-sharp-window}.

In base two put $r_j=\|W/2^j\|$ for $0\le j\le J$. Since
$r_{j-1}=\min(2r_j,1-2r_j)$, we have $r_{j-1}+2r_j\le1$.
Summing and using $r_0=0$ gives $3\sum_{j=1}^Jr_j\le J+r_J$.
The function $r(1-r)$ is concave and increasing on $[0,1/2]$.
Jensen's inequality and the bounded tail give
\[
 S_2(W)\le J\left(\frac13\right)\left(1-\frac13\right)+O(1)
         =\frac{2J}{9}+O(1).
\]
Alternating binary digits attain this bound up to a bounded error.
Take
\[
 U_k=1+4+\cdots+4^{k-1}=\frac{4^k-1}{3},\qquad
 W_k=2U_k,\qquad k\ge2.
\]
For $0\le j\le2k-2$, put $s_j=U_k\bmod 2^{j+1}$.  The alternating
binary digits of $U_k$ give the exact identity
\[
 \min\{s_j,2^{j+1}-s_j\}
       =\frac{2^{j+1}+(-1)^j}{3}\ge2^{j-1}.
\]
It follows that $\|U_k/2^{j+1}\|=1/3+O(2^{-j})$. Hence
$S_2(U_k)=2(2k-1)/9+O(1)$, and $S_2(W_k)=S_2(U_k)$.
By Lemma~\ref{lem:digit-errors} the two constructions attain the
left endpoints of the intervals in Theorem~\ref{thm:critical}.
Nonnegativity of the digit sums excludes positive limits.

\emph{Intermediate values.}
Appending zeros to a base-$b$ expansion does not change the sum,
since $S_b(b^aW)=S_b(W)$ for integers $W\ge1$ and $a\ge0$.
For either extremal sequence $W_k$ and $0<\theta\le1$, choose
$a_k=\lfloor(\theta^{-1}-1)\log_b W_k\rfloor$. Then
\[
 \frac{\log W_k}{\log(b^{a_k}W_k)}\longrightarrow\theta .
\]
The new lengths give $\theta$ times the corresponding left
endpoint. Pure powers of $b$ give zero, completing the intervals.

\emph{A typical length.}
It remains to find where most lengths lie in each interval.
First take $W$ uniform on $\{0,\ldots,b^K-1\}$, so its $K$ digits
are independent. For $j\le K$ the fractional part of $W/b^j$ is
uniform on a grid of $b^j$ points. Thus
\[
 \mathbb E D(W/b^j)=\frac{1-b^{-2j}}6,\qquad
 \mathbb E S_b(W)=K/6+O(1).
\]
The tail beyond $K$ is bounded uniformly. Although the summands
are dependent, changing the digit of weight $b^i$ affects only
terms $j>i$ and changes their sum by at most
$\sum_{j>i}(b-1)b^{i-j}=1$. Reveal the digits one at a time.
At each step the conditional means for the possible next digits
lie in an interval of length at most one, by averaging over the
same remaining digits. The increments of these conditional means
are therefore bounded by one. They are orthogonal since each has
conditional mean zero given the preceding digits. Consequently
$\operatorname{Var}S_b(W)\le K$.

For an arbitrary integer $X$ choose $b^{K-1}\le X<b^K$ and
condition on $m\le W\le X$. This event has probability bounded
away from zero as $X\to\infty$, so Chebyshev's inequality still
gives $S_b(W)/K\to1/6$ in probability. Also
$\log W/K\to\log b$ in probability, since for each $\epsilon>0$
only a vanishing fraction of these lengths is below
$b^{(1-\epsilon)K}$. The last column follows from
\eqref{eq:critical-sums}.
\end{proof}

The binary construction also gives a finite bound. For the
$U_k,W_k$ above and $0\le j\le2k-2$ we have
$e_j(U_k)\ge 2^j/16$. With $a=U_k^2/(4\cdot 2^j)$,
\[
 a^2-H_j(U_k)^2=e_j(U_k)(2a-e_j(U_k))
 \ge a e_j(U_k)\ge U_k^2/64.
\]
Keeping these $2k-1$ terms of \eqref{eq:binary-deficit} gives
\[
 Z(W_k)\ge\frac{(2k-1)W_k^2}{256},\qquad
 F_4(W_k)-\delta_4\le-\frac{3(2k-1)}{32W_k^2}.
\]

\begin{remark}
The case $m=2$ is exceptional.  A pair is a translate of $\{0,d\}$,
where $d\ge1$, and tiles with complement
$\{0,1,\ldots,d-1\}+2d\mathbb Z$.
Thus $P_2(W)=\delta_2=1$ and $N_2(W)=\binom W2$.
The modulus theorem and Proposition~\ref{prop:explicit-window-moment}
include $m=2$, but the first-order expansion is stated only for $m\ge3$.
\end{remark}

\section{The contribution of nonzero gaps}\label{sec:foundation-ordering}
The configuration with no missing levels gives the arithmetic
progression baseline. We bound the excess by letting all gap words
vary independently, and obtain a lower bound by allowing just one
gap to be nonempty. For the upper bound we need to know how many
points are forced to share a word. This follows from row
orthogonality of a Fourier matrix. If two points agree at all earlier
selected digits in one direction and at all selected digits in the
other, a discrepancy inside the next gap would leave no factor of
their row inner product equal to zero.

Throughout this section $k$ has at most two distinct prime factors,
$p_k=P^-(k)$ and $A_k=p_k^{k-k/p_k}$. An index $s\mid k$ in a sum
or product denotes a prime divisor.

\begin{lemma}[A pointwise gap bound]\label{lem:order-fibres}
Let $m=p^\alpha q^\beta$, with distinct primes $p,q$ and
$\alpha,\beta\ge1$, and retain the selected levels and gap variables of
Theorem~\ref{thm:main-two}. Then
\begin{equation*}
 1\le c(I,J)\le
 \prod_{i=1}^{\alpha}P_i^{p^{i-1}q^\beta}
 \prod_{j=1}^{\beta}Q_j^{q^{j-1}p^\alpha}.
\end{equation*}
If all gaps except $g_i$ vanish, then
$c(I,J)=P_i^{p^{i-1}q^\beta}$; if all gaps except $h_j$ vanish, then
$c(I,J)=Q_j^{q^{j-1}p^\alpha}$.
For a prime-power cardinality the same statements hold with the absent
direction omitted.
\end{lemma}
\begin{proof}
Put $u=\max I$ and $v=\max J$, and use CRT coordinates
$G_{p^u}\times G_{q^v}$. For a canonical configuration $A$, form the
$m\times m$ matrix whose rows are indexed by $A$ and whose columns are
the characters with frequencies
\[
 \Lambda=\left\{\sum_{a\in I}d_a p^{u-a}:0\le d_a<p\right\}
 \times
 \left\{\sum_{b\in J}e_b q^{v-b}:0\le e_b<q\right\}.
\]
By the explicit spectrum in \cite[Theorem~1.5(i) and its proof]{Laba2002},
these columns are orthogonal and have squared norm $m$.
The matrix is square, so its distinct rows are orthogonal as well.
For two distinct points $(x,y),(x',y')\in A$, their row inner product is
\[
 \prod_{a\in I}\left(\sum_{d=0}^{p-1}
       e^{2\pi\mathrm i d(x-x')/p^a}\right)
 \prod_{b\in J}\left(\sum_{e=0}^{q-1}
       e^{2\pi\mathrm i e(y-y')/q^b}\right)=0.
\]
A $p$-factor vanishes exactly when the lowest differing base-$p$ digit
of $x,x'$ is the selected digit at level $a$; the analogous assertion
holds for $q$. Consequently every two distinct points differ first
at a selected digit in at least one of the two directions.

Label a point by its $\alpha$ selected base-$p$ digits and its $\beta$
selected base-$q$ digits. Two points with the same label would have
no selected lowest differing digit in either direction, so the labels
are distinct. There are exactly $p^\alpha q^\beta=m$ possible labels;
therefore every label occurs once.

The word in the $i$th base-$p$ gap is determined by the first $i-1$
selected base-$p$ digits and all selected base-$q$ digits. Indeed, if
two points shared these data but had different words in that gap,
their lowest differing base-$p$ digit would precede the $i$th selected
level and could not be selected. Their lowest differing base-$q$
digit, if there were one, could not be selected either. This contradicts
row orthogonality. Thus this gap word is a function on a set of
$p^{i-1}q^\beta$ labels, with $P_i$ possible values. The corresponding
base-$q$ gap is a function on $q^{j-1}p^\alpha$ labels with $Q_j$ possible
values. The full collection of these functions, together with the
selected-digit labels, recovers every coordinate of every point.
The encoding is injective, so multiplying the numbers of possible
functions proves the upper bound. Existence also follows, for example,
by taking the direct product of the one-prime canonical configurations.

If only $g_i$ is nonzero, then $J=\{1,\ldots,\beta\}$. Applying the
selected-$q$ slicing rule of Proposition~\ref{prop:recurrence}
$\beta$ times gives $c(I,J)=c(I,\varnothing)^{q^\beta}$.
The prime-power count in Section~\ref{sec:prime-powers} is
$c(I,\varnothing)=P_i^{p^{i-1}}$, which proves the asserted equality.
The other direction is symmetric, and the prime-power case is already
the same product formula.
\end{proof}

\begin{proposition}[Probability envelopes]\label{prop:order-envelopes}
For $k=\prod_s s^{\alpha_s}$, set
\[
 t_{s,j}(k)=\frac1{s^{k-k/s^j}-1}\quad(1\le j\le\alpha_s).
\]
Then
\begin{equation}\label{eq:order-probability-envelope}
 \sum_{s\mid k}\sum_{j=1}^{\alpha_s}t_{s,j}(k)
 \le\rho_k\le
 \prod_{s\mid k}\prod_{j=1}^{\alpha_s}(1+t_{s,j}(k))-1.
\end{equation}
In particular $\rho_k\ge(A_k-1)^{-1}$, with equality if $k$ is prime.
\end{proposition}
\begin{proof}
For each prime $s\mid k$, write the selected levels as
$a_{s,1}<\cdots<a_{s,\alpha_s}$, put $a_{s,0}=0$, and define
$g_{s,i}=a_{s,i}-a_{s,i-1}-1$ for $1\le i\le\alpha_s$.
By \eqref{eq:canonical-mass}, a gap vector has mass divided by $B_k$
equal to $c(S)\prod_{s,i}s^{-kg_{s,i}}$.
Summing the upper bound of Lemma~\ref{lem:order-fibres} over all
nonnegative gaps gives a product of geometric series. The all-zero
vector contributes $1$. For the lower bound retain the disjoint
families with exactly one positive gap and use the exact count in the
same lemma. Reversing the index $i$ into $j=\alpha_s-i+1$ gives
\eqref{eq:order-probability-envelope}. A prime cardinality has just
one gap, so both bounds coincide.
\end{proof}

In particular every admissible size has a positive proportion of
non-AP tiles. The term $(A_k-1)^{-1}$ comes from the last gap at
the smallest prime, the same gap that controls the modulus tail.
For a prime power the upper bound is attained by
Theorem~\ref{thm:main-prime}.

\section{Examples}\label{sec:examples}

\subsection{Four points}\label{sec:four-example}
For $I=\{a_1<a_2\}$, put $P=2^{a_1-1}$ and $R=2^{a_2-a_1-1}$.
There are $P$ choices of the common digits before the first split and $R$ choices
of the intervening digits in each of its two branches. Hence $n=4PR$, $c(I)=PR^2$ and
\[
 \delta_4=\frac{4!}{4^4}(1-2^{-3})^{-1}(1-2^{-2})^{-1}=\frac17.
\]

\subsection{Six points and products of two primes}\label{sec:six-example}
For $m=pq$, the recurrence gives $C_{1,1}(P,Q)=PQ^p+QP^q-PQ$.
Theorem~\ref{thm:main-two} therefore gives
\begin{equation}\label{eq:pq-closed}
 \begin{split}
 \delta_{pq}=(pq)!\bigg[&
 \frac{1}{(p^{pq}-p)(q^{pq}-q^p)}
 +\frac{1}{(p^{pq}-p^q)(q^{pq}-q)}\\
 &-\frac{1}{(p^{pq}-p)(q^{pq}-q)}\bigg].
 \end{split}
\end{equation}
In particular, for $m=6$, $P=2^g$, $Q=3^h$ and $n=6PQ$,
\begin{equation}\label{eq:six-polynomial}
 C_6(P,Q)=PQ^2+QP^3-PQ,
 \qquad \delta_6=\frac{937}{52514}.
\end{equation}
In $G_{2P}\times G_{3Q}$ the two families of six-point configurations are
\[
 \bigl\{(r+Pd,\,s_d+Qe)\bigr\}_{d,e}
 \quad\text{and}\quad
 \bigl\{(r_e+Pd,\,s+Qe)\bigr\}_{d,e},
 \qquad 0\le d<2,\quad 0\le e<3,
\]
where $0\le r,r_e<P$ and $0\le s,s_d<Q$. The standard complement is a
product of complete residue systems modulo $P$ and $Q$ in the respective
coordinates. For the first family, decompose the first coordinate to
determine $d$, then the second to determine $e$. The second family gives
a unique decomposition in the reverse order. The two families have
$PQ^2$ and $P^3Q$ members and share exactly the $PQ$ products
$\{r,r+P\}\times\{s,s+Q,s+2Q\}$. Their union thus has the full count
in \eqref{eq:six-polynomial}.

For $P=1$, Fourier slicing as in Appendix~\ref{app:alternate-recurrence}
gives two parity classes, each a triple $\{s_d,s_d+Q,s_d+2Q\}$ in $G_{3Q}$.
For six independent Haar samples the probability of the required $3+3$
allocation is $\binom63/2^6=5/16$. Conditional on the two sets of labels,
the ternary samples in the two classes are independent, so their common
fixed-level probability enters as a square.

At $(P,Q)=(2,3)$ the polynomial gives $18+24-6=36$ canonical configurations in $G_{36}$.
By translation invariance, $6\cdot36/36=6$ of them contain $0$, in agreement
with the count for cyclotomic orders $4$ and $9$ in
Kolountzakis and Matolcsi~\cite[Section~5, Step~3]{KM2009}.
For example,
\[
 A=\{0,10,12,22,24,34\},\qquad
 A\oplus\{0,4,8,9,13,17\}=G_{36}.
\]
The four possible level pairs in $G_{36}$ have $(n,c)$ equal to
$(6,1)$, $(18,9)$, $(12,8)$ and $(36,36)$. Their contributions under
\eqref{eq:finite-lifting} are $46656$, $576$, $5832$ and $36$, so
\[
 T(36,6)=53100,\qquad
 \frac{T(36,6)}{\binom{36}{6}}=\frac{4425}{162316}.
\]
For the integer window the diameter bound in Section~\ref{sec:window}
gives $n\le70$. The additional possible moduli are $24,48,54$.
For $24$ and $48$, slice modulo $3$. Each of the three classes has
length $12$ after rescaling. Its pair must have difference of
$2$-adic valuation $2$ or $3$, respectively. Only distances $4$ and
$8$ fit, giving $8$ and $4$ choices per class. For $54$, each parity
slice would require three points congruent modulo $9$ in a window of
length $18$, which is impossible. Thus
\[
 N_6(36)=53100+8^3+4^3=53676.
\]

Theorem~\ref{thm:main-moments} gives
\[
 \mathcal M_6(0)=\delta_6,\qquad
 \mathcal M_6(1)=\frac{199}{1560},\qquad
 \mathcal M_6(2)=\frac{110}{91},\qquad \mathcal M_6(3)=\infty.
\]
The effective window estimate is the six-point bound in the
Introduction. For $t\ge6$ the tails also satisfy
\[
 \frac{10}{21}t^{-3}\le\mathcal H_6(t)\le\frac{2050}{217}t^{-3},
 \qquad
 0<\sum_{n(S)>t}n(S)^2\mu(S)\le\frac{185}{14t}.
\]
Indeed,
\[
 \mu(g,h)=\frac5{324}
 (P^{-5}Q^{-4}+P^{-3}Q^{-5}-P^{-5}Q^{-5}).
\]
The slice $h=0$ gives the lower bound. For the upper bounds, discard
the negative monomial and use
$\sum_{2^g>x}2^{-ag}\le x^{-b}/(1-2^{-a})$ for $a\ge b>0$.
With $T=t/6$, the two positive tail sums have constants $48/31$ and
$9/7$ at exponent $3$; after multiplication by $n(S)^2$, the constants
are $12/7$ and $9/4$ at exponent $1$. Multiplication by
$6^3(5/324)$ and $6(5/9)$, respectively, gives the displayed bounds.
Finally, Theorem~\ref{thm:sharp-window} yields
\[
 \lim_{k\to\infty}(6^k)^2E_6(6^k)=140\delta_6,\qquad
 \lim_{k\to\infty}(6^k+1)^2E_6(6^k+1)=125\delta_6.
\]

\subsection{Twelve points}\label{sec:twelve-example}
For $I=\{a_1<a_2\}$ and $J=\{b\}$, put
$P=2^{a_1-1}$, $R=2^{a_2-a_1-1}$ and $Q=3^{b-1}$, so $n=12PRQ$.
Using \eqref{eq:six-polynomial} in the recurrence gives
\begin{equation}\label{eq:twelve-polynomial}
 C_{12}(P,R,Q)=P(RQ^2+QR^3-RQ)^2+Q(P^3-P)R^6.
\end{equation}
For $(P,R,Q)=(2,1,3)$, this gives $n=72$, $c=180$ and mass
\[
 \frac{12!\,180}{72^{12}}=\frac{9625}{2166612408926208}.
\]
In Corollary~\ref{cor:p-squared-q}, the branching profiles
$(k_1,k_2)=(0,0),(1,0),(1,1),(1,2)$ give the four terms
\[
 \begin{aligned}
 \delta_{12}
 &=\frac{7425}{92648863741}+\frac{3855}{7962393989}
   +\frac{3360}{10616165729}+\frac{140}{2601737}\\
 &=\frac{7952521135146620860}{145408236205341917134327}.
 \end{aligned}
\]

\subsection{Arithmetic progression complements}
For $m=6$ the limiting fraction of tiles with an arithmetic progression
complement is $131285/151794$. The other $20509/151794$ require a
different complement. These proportions refer to a uniform six-point
tile in a growing interval, with no restriction on its period.

\section{Scope and further questions}
The two-prime recursion starts from a global restriction on the
lowest digit. If both first levels are missing, the entire set is
constant in one direction. With three primes a different prime
can separate each pair. For example, in the construction of
Dutkay and Kraus~\cite[Example~4.6]{DK2018} the thirty points
modulo $900$ vary in all three first digits, even though the
selected levels are $\{2\}$ at each prime. A pair may first differ
at a selected binary digit even when another pair needs a ternary
or quinary digit. There is no common first digit on which to start
the two-prime recursion.

Even for two primes, the signed expansion in
Theorem~\ref{thm:array-sum} leaves a counting question. Can the
arrays be grouped into a positive sum indexed only by counts of
branches at each cell, without retaining partitions of the $m$
individual labels? For $p^\alpha q$ the generation sizes in
Theorem~\ref{thm:one-axis} suffice. When both exponents exceed
one, a branch in either direction may still leave both primes
in the problem.

The window problem has a different dividing line. The second
moment is finite for $m\ge5$. At $m=3,4$ a long run of digits can
change the leading error, although most lengths have the same
limiting coefficient. For instance, the ternary strings of ones
and the alternating binary strings give the two extreme losses in
Theorem~\ref{thm:critical}. Appending zeros leaves the digit sum
unchanged and realizes every intermediate coefficient.
\appendix
\section{Exact computations}\label{app:computations}

The accompanying \texttt{Verification} directory contains the
programs and data for this version, including the critical window
checks. The original computational release is available at
\begin{center}
\url{https://github.com/yxxxx-r/integer-tiling-probabilities-two-primes}.
\end{center}
Run \texttt{python calculate.py 6} for $\delta_6=937/52514$ and
$\delta_6/B_6=151794/131285$, or \texttt{python reproduce.py} for
the five groups of checks in this supplement.

The file \path{numerics/results/reference_2_105_recomputed.csv} gives reduced
fractions for $\delta_m$ and $\delta_m/B_m$ at all $94$ admissible sizes
through $105$. These include $37$ prime powers and $57$ two-prime cases.
In the latter cases we compare the gap and array coefficients, also evaluating
Theorem~\ref{thm:one-axis} when one prime exponent is $1$.

The tests cover $15$ fixed-level exact covers, $12$ full arrays and
$102201$ subsets in $17$ windows. Of the $\binom{35}{5}=324632$ six-element
subsets of $G_{36}$ containing zero, $8850$ pass exact cover. Thus
$T(36,6)=36\cdot8850/6=53100$.

For $m=6$ we check $12$ tail thresholds and $16$ windows. For $m=3,4$
we check Section~\ref{sec:sharp-window} in $75$ windows using $9880$
translation-normalized shapes. Lemma~\ref{lem:order-fibres} is tested on
$742$ binary gap vectors and $218$ single-gap polynomial identities.

The program \path{numerics/critical_windows.py} compares the
recursions with direct enumeration of the selected digits at
lengths up to $32$. It checks the digit identities using rational arithmetic,
for lengths up to $5000$, including the effect of appending zeros,
and evaluates the two
normalized errors on the extremal sequences. The limit arguments
in Section~\ref{sec:critical} do not require a computation.

\section{Fourier slicing and conditional Haar probabilities}
\label{app:alternate-recurrence}

Fix distinct primes $p,q$ and finite level sets $I,J$. Write $u=\max I$,
$v=\max J$ and $m=p^{|I|}q^{|J|}$, with $\max\varnothing=0$. We work in
the Chinese remainder coordinates $G_{p^u}\times G_{q^v}$ and use the
shifted lists $I^-,J^-$ of Section~\ref{sec:recurrence}.

\subsection{Fourier slicing}
Put $e_N(t)=\exp(2\pi\mathrm i t/N)$. For $A$ in these coordinates, write
\[
 \widehat{1_A}(\xi,\eta)
   =\sum_{(x,y)\in A}e_{p^u}(x\xi)e_{q^v}(y\eta).
\]
The frequency set of {\L}aba~\cite[Theorem~1.5(i)]{Laba2002} takes the form
\[
 \Lambda_{I,J}=
 \left\{\sum_{a\in I}d_a p^{u-a}:0\le d_a<p\right\}
 \times
 \left\{\sum_{b\in J}e_b q^{v-b}:0\le e_b<q\right\}.
\]
For $|A|=m$, the set $A$ is canonical precisely when these $m$ characters
are pairwise orthogonal on $A$, in which case $\Lambda_{I,J}$ is called a
spectrum of $A$. Indeed, if $a$ is the largest $p$-level at which two
frequencies have different digits, their difference in that coordinate has
order $p^a$. The two coordinate orders are coprime, so the orders of all
nonzero frequency differences belong to $\mathcal D(I,J)$. Each prescribed
order occurs by taking one digit equal to $1$ in one or both coordinates
and subtracting the zero frequency. Orthogonality therefore gives a zero of
the integer mask at a primitive root of each prescribed order, and hence at
all its conjugates. Conversely, those zeros give orthogonality at every
nonzero frequency difference.

Suppose $1\in I$ and let $E_r=\{(x',y):(r+px',y)\in A\}$ for
$0\le r<p$. Lift the frequencies of $\Gamma=\Lambda_{I^-,J}$ to
$G_{p^u}\times G_{q^v}$ using $p$-coordinate representatives in
$[0,p^{u-1})$. Their translates by $(t p^{u-1},0)$ for $0\le t<p$
partition $\Lambda_{I,J}$. For any difference $(\xi,\eta)$ of two lifted
frequencies, grouping the points by $r$ gives
\[
 \widehat{1_A}(\xi+t p^{u-1},\eta)=
 \sum_{r=0}^{p-1} e_p(rt)e_{p^u}(r\xi)
       \widehat{1_{E_r}}(\xi\bmod p^{u-1},\eta).
\]
For distinct frequencies, orthogonality makes the left side zero for every
$t$. Fourier inversion in $t$ shows that each $E_r$ has zero Fourier
coefficient at their difference. For equal frequencies, the left side is
$m$ at $t=0$ and zero otherwise, giving $|E_r|=m/p$. Conversely, if each
$E_r$ has $m/p$ elements and spectrum $\Gamma$, the displayed identity
gives orthogonality for every pair of distinct frequencies in $\Lambda_{I,J}$.
Thus the $p$ slices may be chosen independently from the configurations for
the same lists $(I^-,J)$, giving $c(I,J)=c(I^-,J)^p$.

If $I,J$ are nonempty and $1\notin I\cup J$, the two-prime decomposition
in Section~\ref{sec:recurrence} gives a common lowest digit in at least one
direction. If the common $p$-digit is $r$, then
$A=\{(r+px',y):(x',y)\in E_r\}$ and
$\widehat{1_A}(\xi,\eta)=e_{p^u}(r\xi)
\widehat{1_{E_r}}(\xi\bmod p^{u-1},\eta)$. The $p$-frequencies in
$\Lambda_{I,J}$ then have the same representatives as those in $\Lambda_{I^-,J}$.
Deletion preserves the prescribed orthogonality, with $p$ choices for
the deleted digit. Counting the $q$ choices in the other direction and
the $pq$ choices on the intersection gives \eqref{eq:both-unselected}.

\subsection{Conditional Haar probabilities}
Write $\mu(I,J)$ for the fixed-level mass \eqref{eq:canonical-mass}.
When $1\in I$, the $p$ lowest-digit classes must each receive $h=m/p$
labels. The probability of this allocation of sizes is
$m!/(p^m(h!)^p)$. Given the labels in each class, the higher $p$-digits
and all $q$-digits remain independent and uniform. The slicing rule gives
\[
 \mu(I,J)=\frac{m!}{p^m(h!)^p}\,\mu(I^-,J)^p .
\]
The power is taken at the fixed lists $(I^-,J)$ since every slice must
have those same remaining levels.

When both lists are nonempty and $1\notin I\cup J$, the probability that
all $m$ labels share their lowest $p$-digit is $p^{1-m}$. Conditional on
this event, deletion leaves $m$ independent Haar samples. The analogous
$q$-digit event has probability $q^{1-m}$, and the two events are
independent. Applying inclusion--exclusion to the successful samples gives
\[
 \mu(I,J)=p^{1-m}\mu(I^-,J)+q^{1-m}\mu(I,J^-)
                    -(pq)^{1-m}\mu(I^-,J^-).
\]
When only the $p$-direction remains, an unselected lowest digit gives
$\mu(I,\varnothing)=p^{1-m}\mu(I^-,\varnothing)$. Interchanging the
primes gives the corresponding $q$-rules, and
$\mu(\varnothing,\varnothing)=1$. Summing these masses over the disjoint
level events in \eqref{eq:digit-series} gives $d_m$, which
Theorem~\ref{thm:window} identifies with $\delta_m$.

\par\medskip
\section*{Acknowledgements}
Four of us (Wenchuan Hu, Chao Wang, Erxiao Wang, and Fuhai Zhu) were classmates in the Chern Class at Nankai University. Since December 2024, we have held weekly online meetings to study integer tilings. This paper emerged from those discussions and our collaborative work with Xianyang Xu, a graduate student of Erxiao Wang in the ZJNU Tiling Studio.

OpenAI's ChatGPT and Codex were used to assist with mathematical derivations, literature searches, the development and testing of computational code. We bear full responsibility for all mathematical content in this paper.

\end{document}